\documentclass[12pt,reqno]{amsart}

\usepackage[
    a4paper,
    margin=2.5cm,
    centering,
    headheight=3ex,
    headsep=4ex
]{geometry}

\usepackage[T1]{fontenc}
\usepackage[utf8]{inputenc}

\usepackage{amssymb}

\usepackage{mlmodern}

\usepackage{microtype}

\usepackage{mathtools}
\usepackage{mathrsfs}

\allowdisplaybreaks[4]

\usepackage{booktabs}
\usepackage{array}
\usepackage{longtable}
\usepackage{enumitem}
\usepackage{float}
\usepackage{accents}
\usepackage{cases}

\setlist{
    topsep=4pt,
    itemsep=2pt,
    parsep=0pt
}

\usepackage[dvipsnames]{xcolor}
\usepackage{hyperref}

\hypersetup{
    colorlinks=true,
    linkcolor=MidnightBlue,
    citecolor=MidnightBlue,
    urlcolor=MidnightBlue,
    pdftitle={Zero-Dimensional Cusps of Genus-Two
Siegel Congruence Subgroups},
    pdfauthor={Alok Shukla},
    pdfsubject={Higher-dyadic zero-dimensional cusp counts and the Eisenstein quotient for genus-two Siegel congruence subgroups},
   pdfkeywords={Siegel modular forms, dyadic cusps, zero-dimensional cusps,
Eisenstein quotient, Klingen--Eisenstein series, dyadic quadratic forms}
}

\usepackage[nameinlink,noabbrev]{cleveref}

\numberwithin{equation}{section}

\theoremstyle{plain}

\newtheorem{theorem}{Theorem}[section]
\newtheorem{lemma}[theorem]{Lemma}
\newtheorem{corollary}[theorem]{Corollary}
\newtheorem{proposition}[theorem]{Proposition}

\theoremstyle{definition}

\newtheorem{example}[theorem]{Worked example}

\crefname{theorem}{theorem}{theorems}
\crefname{lemma}{lemma}{lemmas}
\crefname{corollary}{corollary}{corollaries}
\crefname{proposition}{proposition}{propositions}
\crefname{definition}{definition}{definitions}
\crefname{remark}{remark}{remarks}
\crefname{example}{worked example}{worked examples}

\Crefname{theorem}{Theorem}{Theorems}
\Crefname{lemma}{Lemma}{Lemmas}
\Crefname{corollary}{Corollary}{Corollaries}
\Crefname{proposition}{Proposition}{Propositions}
\Crefname{definition}{Definition}{Definitions}
\Crefname{remark}{Remark}{Remarks}
\Crefname{example}{Worked example}{Worked examples}

\newcommand{\redrank}{\mathscr{R}}

\title[Zero-Dimensional Cusps]{%
    Zero-Dimensional Cusps of Genus-Two Siegel Congruence Subgroups
}

\author{Alok Shukla}

\address{%
    School of Arts and Sciences,
    Ahmedabad University,
    Ahmedabad 380009,
    Gujarat, India
}
\email{alok.shukla@ahduni.edu.in}

\date{}



\begin{document}

\begin{abstract}
We determine the number of zero-dimensional cusps of the
genus-two Siegel congruence subgroup $\Gamma_0^{(2)}(N)$
for every positive integer $N$. The main new ingredient is
an explicit orbit count at dyadic levels $N=2^n$. We formulate
the cusp problem in terms of the action of the integral
Siegel parabolic on Lagrangian submodules and organize the
orbit count according to their reductions modulo $2$.
A stabilizer analysis yields a finite-sum formula for the
dyadic contribution, which we evaluate in closed form.
Combining this with the known odd-prime local factors and
a multiplicativity result gives an explicit product formula
for the zero-dimensional cusp count at arbitrary levels.
We then apply this result to the Eisenstein quotient of
scalar-valued Siegel modular forms. Using Satake's boundary
restriction theorem together with the Siegel- and
Klingen--Eisenstein constructions, we obtain a short exact
sequence and a noncanonical vector-space splitting for
every even weight $k\ge6$.
\end{abstract}

\maketitle

\section{Introduction}

Let
$\mathfrak H_2=
\{Z\in M_2(\mathbb C):Z=Z^{\mathsf T},
\ \operatorname{Im}(Z)>0\}$
be the Siegel upper half-space of genus two. For a positive
integer $N$, consider the congruence subgroup
\[
\Gamma_0^{(2)}(N)=
\left\{
\begin{pmatrix}A&B\\C&D\end{pmatrix}
\in\operatorname{Sp}_4(\mathbb Z):
C\equiv0\pmod N
\right\},
\]
and the corresponding Siegel modular variety
$X_N=\Gamma_0^{(2)}(N)\backslash\mathfrak H_2$.
We denote its Satake compactification by
$X_N^{\mathrm{Sat}}$ and its boundary by
$B_N=X_N^{\mathrm{Sat}}\setminus X_N$.

The rational boundary components of the genus-two Siegel modular
variety are associated with nonzero rational isotropic subspaces
of the standard symplectic space $\mathbb Q^4$. There are two
types: isotropic lines, which give rise to one-dimensional
boundary components and are stabilized by Klingen parabolic
subgroups, and Lagrangian planes, which give rise to
zero-dimensional boundary components and are stabilized by
Siegel parabolic subgroups. Upon passage to the quotient by
$\Gamma_0^{(2)}(N)$, the boundary components are parametrized
by its orbits on these rational isotropic subspaces. We denote
the sets of one-dimensional and zero-dimensional boundary
components by $\mathcal C_1(N)$ and $\mathcal C_0(N)$,
respectively, and refer to the elements of $\mathcal C_0(N)$
as zero-dimensional cusps.

For even $k$, let $M_k(\Gamma_0^{(2)}(N))$ denote the space of
holomorphic scalar-valued Siegel modular forms of weight $k$
for $\Gamma_0^{(2)}(N)$, with trivial character. Thus, for
$\gamma=
\begin{pmatrix}A&B\\C&D\end{pmatrix}
\in\Gamma_0^{(2)}(N)$,
a modular form $F$ satisfies
$F\bigl((AZ+B)(CZ+D)^{-1}\bigr)
=\det(CZ+D)^kF(Z)$.
We write $S_k(\Gamma_0^{(2)}(N))$ for the subspace of cusp
forms, consisting of those forms whose constant terms vanish
at every rational boundary component. For elliptic congruence
subgroups $\Gamma$, the notation $M_k(\Gamma)$ and
$S_k(\Gamma)$ will have their usual meanings for elliptic
modular forms and cusp forms, respectively.
We write $v_2$ for the normalized $2$-adic valuation on
integers: for $m\in\mathbb Z\setminus\{0\}$,
$v_2(m)=\max\{j\ge0:2^j\mid m\}$,
and we set $v_2(0)=+\infty$.

We write $C_0(N)=|\mathcal C_0(N)|$ for the number of
zero-dimensional cusps.
The goal of this work is to determine
$C_0(N)$ for every positive integer $N$ and to derive its
consequences for the Eisenstein quotient of scalar-valued
Siegel modular forms (see \Cref{thm:eisenstein-quotient}).

The determination of dimensions of spaces of Siegel modular forms and cusp forms, and in particular the codimension of the cusp-form subspace, is a fundamental problem in the theory of automorphic forms. Such formulas provide quantitative information about these spaces and are closely related to the geometry of the Satake compactification, where the boundary components account for the noncuspidal contribution \cite{MR84842, MR99451, MR871067}. In degree two, several important cases have been studied. Surjectivity results for the Siegel $\Phi$-operator and the resulting codimension formulas are available in the square-free-level setting \cite{BoechererIbukiyama2012}. Explicit dimension formulas have also been obtained for paramodular cusp forms of square-free level \cite{IbukiyamaKitayama2017}. For paramodular groups of arbitrary level, the one- and zero-dimensional cusps and their incidence relations have been determined, with applications to dimension formulas \cite{PoorYuen2013}. Further explicit dimension results are known for congruence subgroups of level four \cite{Tsushima2003}.

For the degree-two Siegel congruence subgroups considered here, an algorithmic description of the one-dimensional cusps at arbitrary levels was developed in \cite{ShuklaThesis2018}. This description was used in \cite{Shukla2018} to derive a codimension formula for levels satisfying $8\nmid N$ and to construct a linearly independent family of Klingen--Eisenstein series at arbitrary levels. The geometric study of these boundary components is complemented by a representation-theoretic construction of Klingen--Eisenstein series at arbitrary levels for both Siegel congruence and paramodular subgroups \cite{SchmidtShukla2019}. The associated pullback formulas were developed further in \cite{ShuklaPullback2021}. For the general theory of Klingen--Eisenstein series, see \cite{Klingen1990}.

The one-dimensional boundary contribution is therefore understood at arbitrary levels. To extend the codimension formula to every positive integer $N$, however, one must also determine the number of zero-dimensional cusps. The odd-prime local factor is known: for an odd prime $p$ and $a\ge1$, put
\begin{align}
 c_p(a)=2a+1+2\bigg(\sum_{j=1}^{a-1}
\varphi\!\left(p^{\min(j,a-j)}\right)
 +\sum_{j=1}^{a-2}\sum_{i=j+1}^{a-1}
 \varphi\!\left(p^{\min(j,a-i)}\right)\bigg).
 \label{eq:intro-odd-local}
\end{align}
This formula is given in \cite{Klein2004} and is recorded in
\cite[Equation~(3-2)]{Shukla2018}.

The corresponding problem at the prime $2$ is more delicate. The classification of quadratic forms over $\mathbb Q_2$ involves additional complications, and the higher dyadic cusp classes were not determined in \cite[Remark~2.23]{Klein2004}. In genus two, the case $N=4$ is covered by the explicit level-four calculations in \cite{Tsushima2003}, while the case $N=2$ is also covered by the known formula. Therefore, the zero-dimensional cusp count used in \cite{Shukla2018} was available only for levels satisfying $8\nmid N$, and the codimension formula in \cite[Theorem~3.5]{Shukla2018} was subject to the same restriction.
Thus, the higher dyadic prime powers $2^n$, $n\ge3$, constituted
the remaining unresolved case in the zero-dimensional cusp
counting problem for genus two. Resolving this case completes
the cusp-counting problem left open in Klein's work and supplies
the missing arithmetic input for extending the codimension
formula of~\cite{Shukla2018} to arbitrary levels.  
For $n\ge0$, let $c_2(n)=C_0(2^n)$, with $c_2(0)=1$. 
The main new
contribution of the present work is an explicit determination
of the dyadic factor $c_2(n)$ for every $n\ge0$.
For a prime $p$, we write $p^a\parallel N$ to mean
that $p^a\mid N$ but $p^{a+1}\nmid N$.
Our main counting result is the following.
\begin{theorem}[Zero-dimensional cusp count at every level]
\label{thm:intro-main}
For every positive integer $N$,
\[
\displaystyle
 C_0(N)=c_2(v_2(N))
 \prod_{\substack{p^a\parallel N\\ p\text{ odd}}}c_p(a),
\]
where $c_2(n)$ is given by Theorem~\ref{thm:full-dyadic-count}.
\end{theorem}

We next describe how the two types of boundary components
contribute to the Eisenstein quotient. 
For each $\mathfrak c\in\mathcal C_1(N)$, let
$\Gamma_{\mathfrak c}$ denote the elliptic congruence subgroup
associated with the corresponding Klingen Levi. 
We consider the Eisenstein quotient
\[
\mathscr E_k(N)=
M_k(\Gamma_0^{(2)}(N))/S_k(\Gamma_0^{(2)}(N)).
\]
Its structure is described in Theorem~\ref{thm:eisenstein-quotient}.
In particular, we obtain a decomposition into contributions
from the zero-dimensional cusps and the cusp-form spaces
associated with the one-dimensional boundary components.
The dyadic count is obtained through a geometric orbit--stabilizer
analysis. The finite double-coset description identifies the cusp
set with the orbits of the integral Siegel parabolic on Lagrangian
submodules of $(\mathbb Z/2^n\mathbb Z)^4$. Reduction modulo $2$
separates these submodules into three relative-position strata.
The transverse stratum consists of a single orbit, while the
intermediate stratum reduces to a one-parameter family whose
orbits can be counted through their stabilizers. The rank-zero
stratum requires the main work. Its elements are represented by
even symmetric graph matrices, leading to an orbit problem for
symmetric binary matrices under a restricted congruence action.

The paper is organized as follows. Section~\ref{sec:finite-quotient}
sets up the symplectic action and its three relative-position strata.
Sections~\ref{sec:rankzero-chart}--\ref{sec:full-cusp-count}
analyze the dyadic orbit strata, determine their orbit counts, and
evaluate $c_2(n).$ Section~\ref{sec:multiplicativity} establishes
the product formula valid for every positive integer $N$.
Section~\ref{sec:eisenstein-quotient} uses the cusp count to
describe the structure of the Eisenstein quotient and its
vector-space decomposition. The conclusion is presented in Section~\ref{sec:conclusion}.

\section{Symplectic setup and the finite cusp quotient}
\label{sec:finite-quotient}

\subsection{Lagrangian submodules and the Siegel parabolic}
Let $R$ be a commutative ring.
We regard elements of \(R^4=R^2\oplus R^2\) as block column vectors
$v=\begin{pmatrix}x\\y\end{pmatrix}$, with
$x,y\in R^2$ and
where \(x\) and \(y\) are themselves column vectors. We equip \(R^4\)
with the standard alternating bilinear form
\[
\langle v,w\rangle=v^tJw,
\qquad
J=\begin{pmatrix}0&I_2\\-I_2&0\end{pmatrix}.
\]
Thus, for \(w=\begin{pmatrix}x'\\y'\end{pmatrix}\), we have
$\langle v,w\rangle=x^ty'-y^tx'$.
Throughout, vectors are written as columns, and matrices act on
column vectors from the left.

We write
$\operatorname{Sp}_4(R)=\{g\in\operatorname{GL}_4(R):g^tJg=J\}$
and
$\operatorname{GSp}_4(R)=\{g\in\operatorname{GL}_4(R):
g^tJg=\nu(g)J\}$, where $\nu(g)\in R^\times$ is the
similitude multiplier. These are the groups of symplectic
transformations and symplectic similitudes, respectively.
We write $\operatorname{Sym}_2(R)$ for the symmetric
$2\times2$ matrices over $R$.

Let $e_1,e_2,f_1,f_2$ denote the standard basis vectors of
$R^4=R^2\oplus R^2$, given by
$e_1=(1,0,0,0)^t$, $e_2=(0,1,0,0)^t$,
$f_1=(0,0,1,0)^t$, and $f_2=(0,0,0,1)^t$.
The standard complementary Lagrangian submodules are
\begin{equation} \label{eq_def_EF}
    E=Re_1\oplus Re_2=R^2\oplus0,
\qquad
F=Rf_1\oplus Rf_2=0\oplus R^2.
\end{equation}
For $A\in\operatorname{GL}_2(R)$ and symmetric $B,C$, set
\begin{equation}
    m(A)=\begin{pmatrix}A&0\\0&A^{-t}\end{pmatrix},\quad
n_+(B)=\begin{pmatrix}I_2&B\\0&I_2\end{pmatrix},\quad
n_-(C)=\begin{pmatrix}I_2&0\\C&I_2\end{pmatrix}.
\end{equation}
These matrices are symplectic; the symmetry of $B$ and $C$ is exactly
the condition imposed by $g^tJg=J$.  The Siegel parabolic, the
stabilizer of $E$, is
\begin{equation}
    P(R)=\left\{
\begin{pmatrix}A&AB\\0&A^{-t}\end{pmatrix}:
A\in\operatorname{GL}_2(R),\ B\in\operatorname{Sym}_2(R)
\right\}.
\end{equation}
The Klingen parabolic is the stabilizer of an isotropic line.  Its
boundary curves and associated Klingen--Eisenstein series enter the
Eisenstein quotient, but the local zero-dimensional cusp calculation
uses the Siegel parabolic.

For $R_n=\mathbb Z/2^n\mathbb Z$, write
$G_n=\operatorname{Sp}_4(R_n)$ and $P_n=P(R_n)$.  Let
$P_n^{\mathrm{int}}$ be the image of the integral Siegel parabolic.
Equivalently, it consists of the displayed matrices with $A$ the
reduction of an integral matrix of determinant $\pm1$ and $B$ any
symmetric matrix modulo $2^n$.  We also use $P^1(R)$ and $P^{\pm}(R)$
for the subgroups in which $\det A=1$ and $\det A\in\{1,-1\}$,
respectively.

An \(R\)-submodule \(\Lambda\subseteq R^4\) is called a
\emph{direct summand} if there exists an \(R\)-submodule
\(M\subseteq R^4\) such that
$R^4=\Lambda\oplus M$.
Equivalently, the inclusion \(\Lambda\hookrightarrow R^4\)
splits.
Throughout, a \emph{Lagrangian submodule} of \(R^4\) means
a free rank-two isotropic direct summand with respect to the
standard symplectic pairing. In particular, this means that
\(\Lambda\cong R^2\), the pairing vanishes identically on
\(\Lambda\), and \(R^4\) admits a complementary submodule
to \(\Lambda\).
We also use the term
\emph{Lagrangian direct summand}, and, when no ambiguity
can arise, simply \emph{Lagrangian}, for such a submodule.
Represent a basis of a Lagrangian submodule \(\Lambda\) by a \(4\times2\) matrix
\[
X=\begin{pmatrix}A\\C\end{pmatrix},
\qquad A,C\in M_2(R),
\]
whose columns are the basis vectors. The isotropy condition is
$X^tJX=0$,
or, equivalently,
$A^tC=C^tA$.
The following standard symplectic-completion fact identifies the
relevant coset space with the set of such submodules \cite{knus2012quadratic}.

\begin{proposition}
\label{prop:symplectic-preserves-lagrangian}
Let $R$ be a commutative ring, and let $\mathcal L(R)$ denote
the set of free rank-two Lagrangian direct summands of the
standard symplectic module $R^4=R^2\oplus R^2$. The symplectic
group $\operatorname{Sp}_4(R)$ acts transitively on
$\mathcal L(R)$, and the stabilizer of
$E=R^2\oplus\{0\}$ is the Siegel parabolic subgroup $P(R)$.
Therefore,
\[
\operatorname{Sp}_4(R)/P(R)\simeq\mathcal L(R).
\]
\end{proposition}
\begin{proof}
Write $\langle\,\cdot,\cdot\,\rangle$ for the standard
symplectic pairing on $R^4$. Since $E$ (ref.~\eqref{eq_def_EF}) is free of rank two
and isotropic, and every element of $\operatorname{Sp}_4(R)$
preserves the pairing, the image $gE$ is also free of rank
two and isotropic for every $g\in\operatorname{Sp}_4(R)$.
Moreover, since $R^4=E\oplus F$ and $g$ is invertible, we
have
$R^4=gE\oplus gF$.
Thus $gE$ is a Lagrangian direct summand of $R^4$.
We prove the converse.

Let \(\Lambda\in\mathcal L(R)\), and choose a basis
\(u_1,u_2\) of \(\Lambda\). Arrange these vectors as
the columns of \(U=\begin{pmatrix}A\\C\end{pmatrix}\),
where \(A,C\in M_2(R)\). The isotropy of \(\Lambda\)
gives \(U^{\mathsf T}JU=0\), or equivalently,
\(A^{\mathsf T}C=C^{\mathsf T}A\).
Since \(\Lambda\) is a direct summand of \(R^4\), the
inclusion \(U:R^2\to R^4\) admits a left inverse.
Thus, there exists \(W\in M_{2\times4}(R)\) such that
\(WU=I_2\). 
Set \(V_0=J^{-1}W^{\mathsf T}=\begin{pmatrix}B_0\\D_0\end{pmatrix}\).
Then \(U^{\mathsf T}JV_0=I_2\). Put
\(K=V_0^{\mathsf T}JV_0=B_0^{\mathsf T}D_0-D_0^{\mathsf T}B_0
=\begin{pmatrix}0&\alpha\\-\alpha&0\end{pmatrix}\),
and choose \(T=\begin{pmatrix}0&\alpha\\0&0\end{pmatrix}\),
so that \(T-T^{\mathsf T}=K\). Replacing \(V_0\) by
\(V=V_0+UT\), we obtain
\(U^{\mathsf T}JV=I_2\) and
\(V^{\mathsf T}JV=K-T+T^{\mathsf T}=0\).
Therefore, \(g=(U\ V)=\begin{pmatrix}A&B\\C&D\end{pmatrix}\)
satisfies \(g^{\mathsf T}Jg=J\), and hence belongs to
\(\operatorname{Sp}_4(R)\). Since \(gE=\operatorname{im}(U)
=\Lambda\), the action is transitive.

It remains to identify the stabilizer of \(E\).
A symplectic matrix
\(g=\begin{pmatrix}A&B\\C&D\end{pmatrix}\)
stabilizes \(E\) if and only if \(C=0\). The symplectic
relations then give \(A^{\mathsf T}D=I_2\), so
\(D=A^{-\mathsf T}\), and
\(B^{\mathsf T}A^{-\mathsf T}=A^{-1}B\). Thus
\(A^{-1}B\) is symmetric, and the stabilizer consists
precisely of the block upper-triangular symplectic
matrices, namely the Siegel parabolic subgroup \(P(R)\).

The orbit map \(g\mapsto gE\) therefore induces the
bijection
\(\operatorname{Sp}_4(R)/P(R)\simeq\mathcal L(R)\).
\end{proof}
For \(S\in M_2(R)\), let
\(\Lambda_S=\{(x,Sx):x\in R^2\}\).
The graph \(\Lambda_S\) is complementary to \(F\), since
every \((x,z)\in R^4\) has the unique decomposition
\((x,z)=(x,Sx)+(0,z-Sx)\). Moreover, the standard
symplectic pairing gives
\(\langle(x,Sx),(x',Sx')\rangle
=x^{\mathsf T}(S-S^{\mathsf T})x'\), so that
\(\Lambda_S\) is isotropic precisely when
\(S=S^{\mathsf T}\). Conversely, if a Lagrangian
submodule \(\Lambda\) is complementary to \(F\), the
projection onto the first factor restricts to an
isomorphism \(\Lambda\to R^2\). Hence \(\Lambda\) is
uniquely the graph of a linear map \(S:R^2\to R^2\),
which must be symmetric by isotropy. Thus symmetric
\(2\times2\) matrices parametrize precisely the
Lagrangian submodules complementary to \(F\). We
refer to this parametrization as the graph chart
associated with \(F\).

\subsection{The finite cusp quotient and reduction strata}

Let $P(\mathbb Q)$ be the Siegel parabolic in
$\operatorname{GSp}_4(\mathbb Q)$.  Rational Lagrangian planes are
parametrized by $\operatorname{GSp}_4(\mathbb Q)/P(\mathbb Q)$.
Each such plane intersects $\mathbb Z^4$ in a primitive rank-two
isotropic direct summand.  Since the integral symplectic form is
unimodular, symplectic completion over $\mathbb Z$ shows that
$\operatorname{Sp}_4(\mathbb Z)$ acts transitively on these summands.
The similitude factor can be removed by an element of $P(\mathbb Q)$,
so this homogeneous space is also
$\operatorname{Sp}_4(\mathbb Z)/P(\mathbb Z)$, where
$P(\mathbb Z)=P(\mathbb Q)\cap\operatorname{Sp}_4(\mathbb Z)$.

The subgroup $\Gamma_0^{(2)}(N)$ is the inverse image of the full
parabolic $P_N$ under reduction modulo $N$.  Reduction of
$\operatorname{Sp}_4(\mathbb Z)$ onto
$\operatorname{Sp}_4(\mathbb Z/N\mathbb Z)$ is surjective, and the
image of $P(\mathbb Z)$ is $P_N^{\mathrm{int}}$.  Hence
\[
C_0(N)=\left|P_N\backslash
\operatorname{Sp}_4(\mathbb Z/N\mathbb Z)/P_N^{\mathrm{int}}\right|.
\]
For $N=2^n$, inversion of representatives gives
\[
C_0(2^n)=|P_n^{\mathrm{int}}\backslash G_n/P_n|
=\#(P_n^{\mathrm{int}}\backslash\mathcal L_n),
\qquad \mathcal L_n=G_n/P_n.
\]
Thus we count orbits of \(P_n^{\mathrm{int}}\) on Lagrangian
submodules, with the restriction \(\det A=\pm1\) built into
the acting group. No choice of basis for a Lagrangian
submodule is included as part of the data.

For $\Lambda\in\mathcal L_n$, let $\bar\Lambda$ denote its
reduction modulo $2$. Since $\Lambda$ is a Lagrangian direct
summand of $R_n^4$, its reduction is a Lagrangian plane in
$\mathbb F_2^4$. Define its relative-position rank with
respect to $\bar E$ by
\begin{equation}
\label{eq_def_rankLambda}
    \redrank(\Lambda)
    :=2-\dim_{\mathbb F_2}(\bar\Lambda\cap\bar E).
\end{equation}
Equivalently, if $\binom{A}{C}$ is a basis matrix for
$\Lambda$, then
$\redrank(\Lambda) =\operatorname{rank}_{\mathbb F_2}(\bar C)$,
the rank of the projection of $\bar\Lambda$ onto the
opposite Lagrangian $\bar F$. In particular, the reduced
Lagrangian always has dimension two, and the values
$\redrank(\Lambda)=0,1,2$ describe, respectively, equality with $\bar E$,
intersection with $\bar E$ in a line, and transversality
to $\bar E$.

To describe the action on the reduced Lagrangians, let
$\rho_{n,1}:G_n\longrightarrow
\operatorname{Sp}_4(\mathbb F_2)$
be reduction modulo $2$, and write
$\overline P_n^{\mathrm{int}}
=\rho_{n,1}(P_n^{\mathrm{int}})$.
Let $\mathcal L_1$ denote the set of Lagrangian
two-dimensional subspaces of $\mathbb F_2^4$.
For $\bar\Lambda\in\mathcal L_1$, we use the same
notation and define
\[
\redrank(\bar\Lambda)
:=2-\dim_{\mathbb F_2}(\bar\Lambda\cap\bar E).
\]
Thus $\redrank(\Lambda)=\redrank(\bar\Lambda)$.
The reduction defines a map
$\mathcal L_n\to\mathcal L_1$, given by
$\Lambda\mapsto\bar\Lambda$, which is equivariant
with respect to the actions of
$P_n^{\mathrm{int}}$ and $\overline P_n^{\mathrm{int}}$.
\begin{proposition}[The three orbits modulo $2$]
\label{prop:three-mod2-orbits}
The group $\overline P_n^{\mathrm{int}}$ acts on
$\mathcal L_1$ with exactly three orbits, namely the
subsets
\[
\mathcal L_1^{(j)}
=
\left\{
\bar\Lambda\in\mathcal L_1:
\redrank(\bar\Lambda)=j
\right\},
\qquad j=0,1,2.
\]
Their cardinalities are $1$, $6$, and $8$,
respectively. In particular, $\mathbb F_2^4$ has
exactly $15$ Lagrangian planes.
\end{proposition}
\begin{proof}
Write \(\bar E=\langle e_1,e_2\rangle\) and
\(\bar F=\langle f_1,f_2\rangle\), where
\(\mathbb F_2^4=\bar E\oplus\bar F\). Let
\(\pi_F:\mathbb F_2^4\to\bar F\) be the projection
onto the second factor. For a Lagrangian plane
\(\bar\Lambda\), put
$j=\redrank(\bar\Lambda) =\operatorname{rank}(\pi_F|_{\bar\Lambda})$.
Equivalently, this is the
rank of the lower block of any basis matrix for
\(\bar\Lambda\). This rank is invariant under the
Siegel parabolic, since its lower block transforms
by multiplication by an invertible matrix.

If \(j=0\), then \(\bar\Lambda\subseteq\bar E\), and
hence \(\bar\Lambda=\bar E\). Thus this stratum consists
of a single plane.
Suppose \(j=2\). Since both \(\bar\Lambda\) and
\(\bar F\) have dimension two, the restriction
\(\pi_F|_{\bar\Lambda}:\bar\Lambda\to\bar F\)
is an isomorphism. Thus, for every \(y\in\mathbb F_2^2\),
there is a unique \(x\in\mathbb F_2^2\) such that
\((x,y)\in\bar\Lambda\). The resulting map \(y\mapsto x\)
is linear, and hence is represented by a unique matrix
\(X\in M_2(\mathbb F_2)\). Therefore
\(\bar\Lambda=\{(Xy,y):y\in\mathbb F_2^2\}\).
The isotropy condition is
\[
y^{\mathsf T}(X^{\mathsf T}-X)y'=0
\qquad\text{for all }y,y'\in\mathbb F_2^2,
\]
which is equivalent to \(X=X^{\mathsf T}\).
Therefore,
\[
X=\begin{pmatrix}a&b\\b&c\end{pmatrix},
\qquad a,b,c\in\mathbb F_2,
\]
so there are \(2^3=8\) planes in this stratum.
The upper unipotent
\(\begin{psmallmatrix}I&B\\0&I\end{psmallmatrix}\),
with \(B=B^{\mathsf T}\), sends the graph of \(X\) to
the graph of \(X+B\). Taking \(B=X\), which is
admissible since \(X\) is symmetric, sends
\(\bar\Lambda_X\) to \(\bar F\), as \(2X=0\) over
\(\mathbb F_2\). Thus the rank-two stratum is a single
orbit.

It remains to consider \(j=1\). In this case
\(\ell=\bar\Lambda\cap\bar E\) is a line in \(\bar E\).
Since we are working over \(\mathbb F_2\), the three
possible choices are
$\ell=\langle e_1\rangle$,
$\langle e_2\rangle$ and 
$\langle e_1+e_2\rangle$.
The Levi subgroup \(\operatorname{GL}_2(\mathbb F_2)\)
acts transitively on these three lines, so we may
fix \(\ell=\langle e_1\rangle\).
Choose a second generator \(v=(x,z)\) of
\(\bar\Lambda\), with \(z\ne0\), since \(j=1\).
Writing \(z=z_1f_1+z_2f_2\), the isotropy condition
\(\langle e_1,v\rangle=0\) gives \(z_1=0\).
Thus \(z=z_2f_2\), and \(z_2=1\) since \(z\ne0\)
over \(\mathbb F_2\). Writing \(x=ae_1+be_2\),
we may replace \(v\) by \(v+ae_1\), without changing
\(\bar\Lambda\), and hence assume \(v=be_2+f_2\).
Thus, for the fixed intersection line, the two
possibilities are
\(\langle e_1,f_2\rangle\) and
\(\langle e_1,e_2+f_2\rangle\).

It follows that the rank-one stratum has
\(3\cdot2=6\) planes. These form a single orbit:
the upper unipotent
\(\begin{psmallmatrix}I&B\\0&I\end{psmallmatrix}\),
with \(B=\operatorname{diag}(0,1)\), fixes \(e_1\)
and sends \(f_2\) to \(e_2+f_2\), thereby interchanging
the two possibilities. Together with the transitivity
of the Levi subgroup on the three choices of \(\ell\),
this proves transitivity on the entire rank-one stratum.

Finally, the reduction of \(P_n^{\mathrm{int}}\) modulo
\(2\) is the full Siegel parabolic over \(\mathbb F_2\).
Indeed, its Levi factor surjects onto
\(\operatorname{GL}_2(\mathbb F_2)\), since
\(\operatorname{GL}_2(\mathbb F_2)
=\operatorname{SL}_2(\mathbb F_2)\) and
\(\operatorname{SL}_2(\mathbb Z)\) surjects onto
\(\operatorname{SL}_2(\mathbb F_2)\). Moreover, every
symmetric matrix over \(\mathbb F_2\) lifts to an
integral symmetric matrix, so the upper unipotent
subgroup also lifts. Thus all the transformations used
above belong to the reduction of
\(P_n^{\mathrm{int}}\).

The three strata are therefore single orbits of
cardinalities \(1,6,8\), respectively. In particular,
\(\mathbb F_2^4\) has \(1+6+8=15\) Lagrangian planes.
\end{proof}

The proposition describes the orbit decomposition only
after reduction modulo $2$. In particular, it does not
assert that each reduction-rank stratum in $\mathcal L_n$
is a single $P_n^{\mathrm{int}}$-orbit. Distinct
Lagrangian submodules over $R_n$ can have the same
reduction modulo $2$, and the corresponding lifts may
belong to different orbits. We analyze these submodules
separately in the subsequent sections. In the rank-zero
case, we show that they admit a graph description in
terms of even symmetric matrices
(Section~\ref{sec:rankzero-chart}). In the rank-one
case, we use the stabilizer of an intermediate
Lagrangian to obtain an adapted description
(Section~\ref{sec:rank-one-lagrangian}). Finally, the
rank-two case is described by a graph chart over $F$
(Section~\ref{sec:rank-two-lagrangian}).

\section{The rank-zero case}
\label{sec:rankzero-chart}
We now begin the orbit count for the action of
$P_n^{\mathrm{int}}$ on Lagrangian submodules by focusing
on the rank-zero stratum. Our first task is to describe
these submodules explicitly in graph coordinates and to
determine the induced parabolic action on the corresponding
symmetric matrices. This description will provide the
framework for the orbit calculations in the next two
sections.

The rank-zero stratum consists of those Lagrangian submodules \(\Lambda\in\mathcal L_n\) whose reduction modulo \(2\) is \(\bar E\). We will describe these submodules explicitly in graph coordinates. The key observation is that the graph matrix must be even and symmetric. Thus the rank-zero stratum can be parametrized by symmetric matrices modulo \(2^{n-1}\), as established in the following lemma.

\begin{lemma}[Graph description of the rank-zero stratum]
\label{lem:rankzero-even-graph}
Let $\Lambda\in\mathcal L_n$ be a Lagrangian submodule.
Then $\redrank(\Lambda)=0$ if and only if there exists a unique
symmetric matrix $Q\in
\operatorname{Sym}_2(\mathbb Z/2^{n-1}\mathbb Z)$ such that
$\Lambda=\{(x,2Qx):x\in R_n^2\}$.
Here $2Q$ denotes the well-defined matrix over $R_n$
obtained by multiplying any integral representative of $Q$
by $2$.
\end{lemma}

\begin{proof}
Choose $g\in\operatorname{Sp}_4(R_n)$ whose first two
columns form a basis of $\Lambda$, and write its first
block column as $\binom{A}{C}$, with $A,C\in M_2(R_n)$.
The condition $\redrank(\Lambda)=0$ means that
$\bar\Lambda=\bar E$, and hence $\bar C=0$.

Reducing the symplectic identity $g^tJg=J$ modulo $2$
gives $\bar g^{\,t}\bar J\bar g=\bar J$.
If $\bar g x=0$, then
$\bar Jx=\bar g^{\,t}\bar J\bar g x=0$.
Since $\bar J$ is invertible, $x=0$. Hence $\bar g$
is invertible, and its first two columns are linearly
independent over $\mathbb F_2$.
As $\bar C=0$, these columns have the form
$\binom{\bar A}{0}$, so the columns of $\bar A$ are
linearly independent in $\mathbb F_2^2$. Hence
$\bar A$ is invertible. Thus $\det(\bar A)\ne0$ in
$\mathbb F_2$, so $\det(A)$ is odd and hence a unit
in $R_n$. Therefore, $A$ is invertible over $R_n$.

It follows that $\Lambda$ is the graph of
$S=CA^{-1}$. The isotropy of $\Lambda$ gives
$A^tC=C^tA$, and hence
$S=CA^{-1}=A^{-t}C^t=S^t$.
Thus $S$ is symmetric. Moreover, $\bar C=0$ implies
that $S$ is even. Hence $S=2Q$ for a unique matrix
$Q$ modulo $2^{n-1}$. Since $S$ is symmetric, so is $Q$.

Conversely, every symmetric matrix $Q$ modulo
$2^{n-1}$ defines an even symmetric matrix $S=2Q$
over $R_n$. Its graph is a Lagrangian direct summand
whose reduction is $\bar E$, and therefore has rank
zero. This establishes the claimed parametrization.
\end{proof}

The lemma identifies the rank-zero stratum with
$\operatorname{Sym}_2(\mathbb Z/2^{n-1}\mathbb Z)$.
We now determine the induced action of
$P_n^{\mathrm{int}}$ on this space of symmetric matrices.
Put $R_n=\mathbb Z/2^n\mathbb Z$. For
$A\in\operatorname{GL}_2(R_n)$ with $\det A=\pm1$
and $T=T^t\in M_2(R_n)$, the action of
$m(A)n_+(T)\in P_n^{\mathrm{int}}$ sends
$\Lambda_Q$ to $\Lambda_{Q'}$, where
\begin{equation}
Q'=A^{-t}Q(I_2+2TQ)^{-1}A^{-1}.
\label{eq:Qaction}
\end{equation}
The inverse exists because $I_2+2TQ$ is congruent to
the identity modulo $2$.
\begin{example}[A rank-zero graph and its parabolic translate]
Work over $R_3=\mathbb Z/8\mathbb Z$. Let $\Lambda$
be spanned by the columns $v_1=(1,0,2,0)^t$ and
$v_2=(0,1,0,4)^t$. Their upper block is $I_2$ and
their lower block is $C=\operatorname{diag}(2,4)$.
Thus $\Lambda$ is the graph of
$S=\operatorname{diag}(2,4)=2Q$, where
$Q=\operatorname{diag}(1,2)$ modulo $4$.
Now take $T=\operatorname{diag}(1,0)$ and use
$A=I_2$ in the parabolic action. Then
$I_2+2TQ=\operatorname{diag}(3,1)$, whose inverse
modulo $4$ is again $\operatorname{diag}(3,1)$.
By \eqref{eq:Qaction}, the transformed matrix is
$Q'=\operatorname{diag}(3,2)$ modulo $4$, corresponding
to the graph matrix $S'=2Q'=\operatorname{diag}(6,4)$
modulo $8$. Thus $S$ and $S'$ are distinct even symmetric
graph matrices belonging to the same
$P_3^{\mathrm{int}}$-orbit.
\end{example}

For $Q\ne0$, define its content exponent by
$e=e(Q):=\max\{0\le j<n-1:Q\equiv0\pmod{2^j}\}$.
Then $Q=2^eQ_0$, where $Q_0$ is a uniquely determined
primitive symmetric matrix modulo $2^L$, with
$L=n-1-e$. Since the matrices multiplying $Q$ on the
left and right in \eqref{eq:Qaction} are invertible,
the ideal generated by its entries is preserved.
Hence, $e$ is invariant under the action. To see this, let $I(Q)$ denote the ideal generated by the entries of
$Q$ in $\mathbb Z/2^{n-1}\mathbb Z$. By
\eqref{eq:Qaction}, we have $Q'=UQV$ for invertible
matrices $U$ and $V$. Thus every entry of $Q'$ is a
linear combination of the entries of $Q$, giving
$I(Q')\subseteq I(Q)$. Applying the inverse
transformation gives $I(Q)\subseteq I(Q')$, and hence
$I(Q')=I(Q)$. Hence, the largest power of $2$
dividing every entry of $Q$, namely the content
exponent $e$, is invariant under the action.
Dividing \eqref{eq:Qaction} by $2^e$ gives the induced
action on $Q_0$:
\begin{equation}
Q_0'=A^{-t}Q_0(I_2+2^tTQ_0)^{-1}A^{-1},
\qquad t=e+1.
\label{eq:Q0-induced-action}
\end{equation}
Here the matrices are understood modulo $2^L$.

We now consider primitive symmetric matrices $Q_0$ for
which the reduction $\overline{Q_0}$ is singular over
$\mathbb F_2$. Since $Q_0$ is primitive,
$\overline{Q_0}\ne0$. As $\overline{Q_0}$ is a
singular $2\times2$ matrix, it therefore has rank one.
In particular, $\det Q_0$ is even.
For a residue class $d$ modulo $2^L$, put
$\nu_L(d)=\min\{v_2(\widetilde d),L\}$, where
$\widetilde d$ is any integer representative of $d$.
This is independent of the representative. We write
$s=\nu_L(\det Q_0)$ for the truncated $2$-adic valuation
of the determinant. Thus $1\le s\le L$, with $s=L$
precisely when $\det Q_0$ vanishes modulo $2^L$.
Taking determinants in \eqref{eq:Q0-induced-action}
gives
$\det Q_0'=\det(A)^{-2}\det(Q_0)
\det(I_2+2^tTQ_0)^{-1}$.
Both factors multiplying $\det(Q_0)$ are units
modulo $2^L$. Therefore, $s$ is invariant under the
induced action.

\section{Diagonal representatives and direct stabilizer counts}
\label{sec:two-scale-normal-form}

With the graph-coordinate description and the induced
$P_n^{\mathrm{int}}$-action established in the preceding
section, we now turn to the orbit count for the singular
reductions in the rank-zero case. Throughout this section,
equivalence is understood with respect to the action
\eqref{eq:Q0-induced-action}. Thus, our aim is to count the
orbits of the corresponding Lagrangian submodules under
$P_n^{\mathrm{int}}$, using their symmetric graph matrices
as coordinates.

Write $R_L=\mathbb Z/2^L\mathbb Z$, and let
$\mathbb Z_2$ denote the ring of $2$-adic integers, namely
the completion of $\mathbb Z$ with respect to the
$2$-adic valuation. A lift of a matrix
$Q_0\in\operatorname{Sym}_2(R_L)$ means a symmetric matrix
$\widetilde Q_0\in\operatorname{Sym}_2(\mathbb Z_2)$ whose
reduction modulo $2^L$ is $Q_0$. Recall that the
$2$-adic valuation $v_2(x)$ of a nonzero
$x\in\mathbb Z_2$ is the largest integer $j\geq0$ for
which $2^j$ divides $x$, with $v_2(0)=\infty$. We define
the truncated valuation of the determinant by
\[
 s=\nu_L(\det Q_0)
 :=\min\{v_2(\det\widetilde Q_0),L\}.
\]
This definition is independent of the chosen lift,
since the determinants of any two lifts are congruent
modulo $2^L$.

Since $Q_0$ is primitive, a singular reduction
$\overline{Q_0}$ has rank one over $\mathbb F_2$. We organize
these matrices according to the truncated $2$-adic
valuation
$s=\nu_L(\det Q_0)$, where $1\leq s\leq L$. For
$1\leq s<L$, an odd-pivot reduction gives a diagonal
representative of the form $\operatorname{diag}(a,2^s b)$,
with $a$ and $b$ odd. Instead of classifying the possible
unit parameters, we compute the stabilizer of an arbitrary
such representative under the induced parabolic action.
We show that its order depends only on $L,t,s$, thereby
obtaining the orbit count directly. The boundary case
$s=L$, in which the second diagonal entry vanishes modulo
$2^L$, is treated separately.

For $q\ge0$, put $U_q=(\mathbb Z/2^q\mathbb Z)^\times$,
with $U_0$ trivial, and let
\[
\mu(q)=|U_q/U_q^2|=
\begin{cases}
1,&q=0,1,\\
2,&q=2,\\
4,&q\ge3.
\end{cases}
\]
The function $\mu(q)$ records the number of square roots of an
odd quadratic residue modulo $2^q$. More precisely, for an odd
integer $a$, the congruence $x^2\equiv a\pmod{2^q}$ is solvable
if and only if $a\equiv 1\pmod{2^{\min(q,3)}}$, and in that
case it has exactly $\mu(q)$ solutions modulo $2^q$.
This is the standard square-root criterion for powers of $2$;
see \cite{lozano2019number}.
Since the squaring map on $U_q$ is a group
homomorphism, every nonempty fiber has cardinality
equal to the size of its kernel, namely $\mu(q)$.

\begin{theorem}[Matrices with singular reduction: normal forms and stabilizer counts]
\label{thm:count}
Let $n\ge2$, $0\le e\le n-2$, and put $L=n-1-e$ and
$t=e+1$. Let $Q_0\in
\operatorname{Sym}_2(\mathbb Z/2^L\mathbb Z)$ be primitive,
with $\operatorname{rank}_{\mathbb F_2}(\overline{Q_0})=1$,
and set $s=\nu_L(\det Q_0)$.
After choosing a symmetric $2$-adic lift of $Q_0$, a
determinant-one congruence puts its reduction modulo $2^L$
in the form
\begin{equation}
Q_0\sim
\begin{cases}
\operatorname{diag}(a,2^sb),&s<L,\\
\operatorname{diag}(a,0),&s=L,
\end{cases}
\label{eq:two-scale-diagonal}
\end{equation}
where $a,b\in\mathbb Z_2^\times$ in the first case and
$a\in\mathbb Z_2^\times$ in the second. Here congruence
is by an element of $\operatorname{SL}_2(\mathbb Z_2)$.
For $1\le s<L$, define
\begin{align}
&q_\alpha=\min(L,t),\quad
&q_\beta=\min(L-s,t+s),\quad
&M=\max(q_\alpha,q_\beta),\quad
m=\min(q_\alpha,q_\beta), \nonumber \\
&\rho=\min(L,t+s),\quad
&\rho_2=\min(L,t+2s), \quad
&\epsilon=\mathbf 1_{\{s<\min(M,3)\}}. \quad
\label{eq:two-scale-effective-exponents}
\end{align}
Then every orbit in the stratum with fixed $s$ has the same
size, and the number of such orbits is
\begin{equation}
N_{e,s}
=\frac{2^{M-1}2^{m-1}}
{2^{\max(M-3,0)+\epsilon}}.
\label{eq:two-scale-count}
\end{equation}
When $s=L$, equivalently $\det Q_0=0$ modulo $2^L$, put
$q_\alpha=\min(L,t)$. The number of orbits is
\begin{equation}
N_{e,L}=\mu(q_\alpha).
\label{eq:two-scale-boundary-count}
\end{equation}
\end{theorem}

\begin{proof}
\smallskip
\noindent\emph{Odd-pivot normal form.}
Since $\overline{Q_0}$ is a nonzero symmetric rank-one
matrix over $\mathbb F_2$, it has the form $vv^t$ for
some nonzero $v=(v_1,v_2)^t$. Thus at least one
diagonal entry is odd. After a determinant-one
interchange of coordinates if necessary, we may write
$Q_0=\begin{pmatrix}x&y\\y&z\end{pmatrix}$ with $x$
odd.

Choose an integer $r$ satisfying
$xr+y\equiv0\pmod{2^L}$ and put
$P=\begin{pmatrix}1&r\\0&1\end{pmatrix}
\in\operatorname{SL}_2(\mathbb Z)$. Then
\[
P^tQ_0P\equiv
\begin{pmatrix}
x&0\\
0&x^{-1}\det Q_0
\end{pmatrix}
\pmod{2^L}.
\]
Since $x$ is odd, multiplication by $x^{-1}$ does not
change the $2$-adic valuation of the determinant.
Therefore, the second diagonal entry has valuation $s$
if $s<L$, and vanishes modulo $2^L$ if $s=L$. This
establishes the normal forms in \eqref{eq:two-scale-diagonal}.

Finally, this congruence is an actual transformation
under the acting parabolic: taking the Levi parameter
$A=P^{-1}$ gives $A^{-t}Q_0A^{-1}=P^tQ_0P$.
Both the coordinate interchange and the shear are integral
matrices of determinant one, so they belong to the
allowed integral Levi subgroup. Hence the original
matrix and its diagonal representative lie in the
same $P_n^{\mathrm{int}}$-orbit.

\smallskip
\noindent\emph{The stabilizer equation.}
First suppose $1\le s<L$, and write
$c=2^sb$, $D=\operatorname{diag}(a,c)$, and $S=2^tD$.
Consider the Lagrangian with basis matrix
$X=\binom{I_2}{2^tD}$ over $R_n=\mathbb Z/2^n\mathbb Z$.
An element of the integral Siegel parabolic has the form
$g(A,T)=\begin{pmatrix}A&AT\\0&A^{-t}\end{pmatrix}$,
where $\det A=\delta\in\{1,-1\}$ and $T=T^t$.
We write
\[
\mathcal A_D=
\{A:\text{ there exists }T=T^t\text{ such that }
g(A,T)\Lambda_D=\Lambda_D\},
\]
where $\Lambda_D$ denotes the column span of $X$.
Thus $\mathcal A_D$ is the projection of the stabilizer
of $\Lambda_D$ onto its Levi factor. For
$A\in\mathcal A_D$, put
\[
\mathcal T_D(A)=
\{T\in\operatorname{Sym}_2(R_n):
g(A,T)\Lambda_D=\Lambda_D\}.
\]
The stabilizer of $\Lambda_D$ consists precisely of the
elements $g(A,T)$ with $A\in\mathcal A_D$ and
$T\in\mathcal T_D(A)$.

The equality $g(A,T)\Lambda_D=\Lambda_D$ is equivalent
to $g(A,T)X=XU$ for some invertible matrix $U$.
Comparison of the upper blocks gives
$U=A(I_2+TS)$, while comparison of the lower blocks gives
$A^{-t}S=SA(I_2+TS)$.

Put $H=A^tDA$. Multiplying the latter identity by $A^t$
on the left, substituting $S=2^tD$, and cancelling $2^t$
shows that, since $n=L+t$, the stabilizer condition is
\begin{equation}
D-H\equiv 2^tHTD\pmod{2^L}.
\label{eq:direct-stabilizer}
\end{equation}
Write $A=\begin{pmatrix}p&q\\r&u\end{pmatrix}$ and
$H=\begin{pmatrix}h&k\\k&\ell\end{pmatrix}$.
Since $A$ is a Levi component from the integral
parabolic, we choose an integral lift with
$\det A=\delta=\pm1$ and use the same notation for
its entries. We regard $a,b,c,h,k,\ell$ as
$2$-adic integers in the valuation and Smith
normal form calculations below.
Since $t\ge1$, reduction of \eqref{eq:direct-stabilizer}
modulo $2$ gives
$\overline H=\overline D=\operatorname{diag}(1,0)$.
On the other hand,
\[
\overline H
=\overline A^{\,t}
\begin{pmatrix}1&0\\0&0\end{pmatrix}
\overline A
=
\begin{pmatrix}
\bar p^2&\bar p\bar q\\
\bar p\bar q&\bar q^2
\end{pmatrix}.
\]
Thus $p$ is odd and $q$ is even. Since $A$ is invertible,
it follows that $u$ is odd. In particular,
$h=ap^2+cr^2$ is odd. The other entries are
$k=apq+cru$ and $\ell=aq^2+cu^2$, and the determinant
identity is
\begin{equation}
h\ell-k^2=(\det A)^2ac=ac=2^sab.
\label{eq:direct-det-identity}
\end{equation}

Write $T=\begin{pmatrix}x&y\\y&z\end{pmatrix}$.
Expanding the stabilizer equation
\eqref{eq:direct-stabilizer} directly gives
\begin{align}
2^ta(hx+ky)&\equiv a-h,
\label{eq:direct-stab-11}\\
2^tc(hy+kz)&\equiv-k,
\label{eq:direct-stab-12}\\
2^ta(kx+\ell y)&\equiv-k,
\label{eq:direct-stab-21}\\
2^tc(ky+\ell z)&\equiv c-\ell.
\label{eq:direct-stab-22}
\end{align}
All congruences are modulo $2^L$.

\smallskip
\noindent\emph{Solvability criterion.}
Equation~\eqref{eq:direct-stab-12} immediately implies
$k\equiv0\pmod{2^\rho}$, where
$\rho=\min(L,t+s)$. Since $\rho\ge s+1$, we have
$v_2(k)\ge s+1$. The determinant identity
$h\ell-k^2=ac$, together with $h$ odd and
$v_2(ac)=s$, therefore gives $v_2(\ell)=s$.
Equation~\eqref{eq:direct-stab-11} gives
$h\equiv a\pmod{2^{q_\alpha}}$, where
$q_\alpha=\min(L,t)$. Put
$\rho_2=\min(L,t+2s)$. The left side of
\eqref{eq:direct-stab-22} is divisible by
$2^{\rho_2}$: its two summands have valuations at least
$t+s+v_2(k)\ge t+2s+1$ and
$t+s+v_2(\ell)=t+2s$, respectively.
Hence $\ell\equiv c\pmod{2^{\rho_2}}$.
Using $h\ell-k^2=ac$, we obtain
\[
h(\ell-c)+c(h-a)=k^2.
\]
Since $2\rho\ge\rho_2$, both $k^2$ and
$h(\ell-c)$ are divisible by $2^{\rho_2}$.
It follows that $c(h-a)$ is divisible by
$2^{\rho_2}$. Therefore,
$h\equiv a\pmod{2^{q_\beta}}$, where
$q_\beta=\rho_2-s=\min(L-s,t+s)$.
Combining the two congruences for $h$, we obtain
the necessary conditions
\begin{equation}
h\equiv a\pmod{2^M},
\qquad
k\equiv0\pmod{2^\rho},
\label{eq:direct-criterion}
\end{equation}
where $M=\max(q_\alpha,q_\beta)$.

Conversely, suppose that \eqref{eq:direct-criterion}
holds. Since $M\ge q_\beta=\rho_2-s$ and
$2\rho\ge\rho_2$, the identity
\[
h(\ell-c)=k^2-c(h-a)
\]
shows that $\ell\equiv c\pmod{2^{\rho_2}}$.
In particular, $v_2(\ell)=s$.

We first choose $y$ to satisfy
\begin{equation}
2^tac\,y\equiv-k\pmod{2^L}.
\label{eq:common-y}
\end{equation}
Such a choice exists precisely because
$k$ is divisible by $2^\rho$ and $a$ is odd.
We can then choose $x$ to satisfy
\eqref{eq:direct-stab-11}, since its coefficient
$2^tah$ has valuation $t$ and the right side,
after inserting the chosen $y$, is divisible by
$2^{q_\alpha}$. Similarly, we can choose $z$ to
satisfy \eqref{eq:direct-stab-22}, since its
coefficient $2^tc\ell$ has valuation $t+2s$,
and the corresponding right side is divisible by
$2^{\rho_2}$.

It remains to verify the two off-diagonal equations.
Let $E_{ij}$ denote the left side minus the right
side of the corresponding congruence in
\eqref{eq:direct-stab-11}--\eqref{eq:direct-stab-22}. Direct calculation,
using $h\ell-k^2=ac$, gives
\begin{align}
E_{21}-\frac{k}{h}E_{11}
=\frac{a}{h}(2^tac\,y+k), \qquad
E_{12}-\frac{k}{\ell}E_{22}
=\frac{c}{\ell}(2^tac\,y+k).
\label{eq:direct-stab-identities}
\end{align}
Here $k/h$ and $k/\ell$ are $2$-adic integers,
and $c/\ell$ is a unit, since $h$ is odd and
$v_2(k)\ge s+1$, $v_2(\ell)=v_2(c)=s$.
Thus the choice of $y$ in \eqref{eq:common-y},
together with $E_{11}=E_{22}=0$, makes both
off-diagonal equations hold. This proves that
\eqref{eq:direct-criterion} is also sufficient.
Therefore, the Levi components occurring in the
stabilizer are precisely those satisfying
\eqref{eq:direct-criterion}.

\smallskip
\noindent\emph{Counting the Levi components.}
Using $h=ap^2+cr^2$, the first condition in
\eqref{eq:direct-criterion} becomes
\begin{equation}
p^2\equiv1-2^s(b/a)r^2\pmod{2^M}.
\label{eq:direct-square-condition}
\end{equation}
An odd unit modulo $2^M$ is a square precisely when it
is congruent to $1$ modulo $2^{\min(M,3)}$; when this
condition holds, it has $\mu(M)$ square roots.

Put $j=\min(M,3)$. If $s\ge j$, the right side of
\eqref{eq:direct-square-condition} is automatically
congruent to $1$ modulo $2^j$, so $r$ is unrestricted.
If $s<j$, the square condition requires
$2^sr^2\equiv0\pmod{2^j}$. Since $1\le s<j\le3$,
this is equivalent to $r$ being even. Thus $r$ is
unrestricted if $\epsilon=0$ and must be even if
$\epsilon=1$.
There are therefore $\mu(M)2^{M-\epsilon}$ choices for
the first column $(p,r)^t$ modulo $2^M$, and hence
$\mu(M)2^{M-\epsilon}2^{2(n-M)}$ choices modulo $2^n$.

Let $\delta=\det A\in\{1,-1\}$. Since $p$ is odd,
the determinant equation gives
$u=p^{-1}(\delta+qr)$. Moreover,
$pk=hq+cr\delta$,
so the second condition in \eqref{eq:direct-criterion}
determines $q$ uniquely modulo $2^\rho$, leaving
$2^{n-\rho}$ choices modulo $2^n$. There are two
choices for $\delta$, after which $u$ is determined.
We obtain
\begin{equation}
|\mathcal A_D|
=\mu(M)2^{3n-M-\rho+1-\epsilon}.
\label{eq:direct-A-count}
\end{equation}

\smallskip
\noindent\emph{Counting the symmetric parameters.}
After reducing the stabilizer equation to modulus $2^L$,
consider the linear map
\[
\Phi:\operatorname{Sym}_2(\mathbb Z/2^L\mathbb Z)
\longrightarrow M_2(\mathbb Z/2^L\mathbb Z),
\qquad
T\longmapsto HTD.
\]
Since the inhomogeneous equation is solvable, let $T_0$
be one particular solution. By linearity, every solution
is uniquely of the form $T=T_0+S$, with
$S\in\ker\Phi$. Thus the solution set is an affine
translate of $\ker\Phi$, and in particular has
cardinality $|\ker\Phi|$.
We regard the space of symmetric $2\times2$ matrices as
a free module with basis
\[
E_1=\begin{pmatrix}1&0\\0&0\end{pmatrix},\qquad
E_2=\begin{pmatrix}0&1\\1&0\end{pmatrix},\qquad
E_3=\begin{pmatrix}0&0\\0&1\end{pmatrix}.
\]
We identify $M_2(\mathbb Z/2^L\mathbb Z)$ with a free
module of rank four using the standard matrix-unit basis
and the coordinate ordering $(11,12,21,22)$.
With respect to these bases, the map $\Phi$ is represented
by the matrix
\[
B=\begin{pmatrix}
ah&ak&0\\
0&ch&ck\\
ak&a\ell&0\\
0&ck&c\ell
\end{pmatrix}.
\]
Indeed, the columns of $B$ are the coordinate vectors
of $HE_1D$, $HE_2D$, and $HE_3D$, respectively.
We have $v_2(k)\ge s+1$, $v_2(\ell)=s$,
$h$ and $a$ are odd, and
$h\ell-k^2=ac$.

Recall that the determinantal divisors of an integer matrix
are the gcds of its minors of successive sizes. By the
Smith normal form theorem, their successive quotients are
the invariant factors. Since we work modulo powers of $2$,
it suffices to determine their $2$-adic valuations.
We verify the valuations of all minors of $B$.
For the $2\times2$ minors, the following table lists
the determinants for all six pairs of rows and all
three pairs of columns, up to sign:
\[
\begin{array}{c|ccc}
\text{Rows}&(x,y)&(x,z)&(y,z)\\ \hline
(1,2)&ach^2&achk&ack^2\\
(1,3)&a^2(h\ell-k^2)&0&0\\
(1,4)&achk&ach\ell&ack\ell\\
(2,3)&-achk&-ack^2&-ack\ell\\
(2,4)&0&0&c^2(h\ell-k^2)\\
(3,4)&ack^2&ack\ell&ac\ell^2
\end{array}
\]
Every minor is divisible by $2^s$, since
$v_2(ac)=s$. Moreover, the minors $ach^2$ and
$a^2(h\ell-k^2)=a^3c$ have valuation exactly $s$.
Thus the minimum valuation of the $2\times2$ minors
is exactly $s$.

There are four $3\times3$ minors, one for each
choice of three rows. Up to sign, they are
\[
\begin{array}{c|c}
\text{Rows}&\text{Determinant}\\ \hline
(1,2,3)&a^2ck(h\ell-k^2)\\
(1,2,4)&ac^2h(h\ell-k^2)\\
(1,3,4)&a^2c\ell(h\ell-k^2)\\
(2,3,4)&ac^2k(h\ell-k^2)
\end{array}
\]
The first and fourth have valuation at least $3s+1$,
because $v_2(k)\ge s+1$. The second and third have
valuation exactly $3s$, since $h$ and $a$ are units
and $v_2(c)=v_2(\ell)=s$. Thus every $3\times3$
minor is divisible by $2^{3s}$, and the minimum
valuation is exactly $3s$.

Finally, the entry $ah$ is odd, so the minimum
valuation of the $1\times1$ minors is zero.
The minimum valuations of the minors of sizes
$1,2,3$ are therefore $0,s,3s$, respectively.
Since $B$ has full column rank, the determinantal
divisors give the following Smith invariant factors: $1$, $2^s$ and $2^{2s}$.

After restoring the factor $2^t$ in the stabilizer
equation, the kernel modulo $2^L$ consequently has
size
\[
2^{\min(L,t)+\min(L,t+s)+\min(L,t+2s)}
=2^{q_\alpha+\rho+\rho_2}.
\]
Since $n=L+t$, every solution modulo $2^L$ has exactly
$2^t$ lifts modulo $2^n$ in each of the three independent
entries of the symmetric matrix $T$. Moreover, all these
lifts satisfy the original stabilizer congruence, since
changing $T$ by $2^LS$ changes its left-hand side by a
multiple of $2^{L+t}=2^n$. Thus each solution modulo
$2^L$ has exactly $2^{3t}$ lifts modulo $2^n$. Hence, for every Levi component
in the stabilizer,
\begin{equation}
|\mathcal T_D(A)|
=2^{3t+q_\alpha+\rho+\rho_2}.
\label{eq:direct-T-count}
\end{equation}

\smallskip
\noindent\emph{Orbit size and the number of orbits.}
For $n\ge2$,
$|\operatorname{SL}_2(\mathbb Z/2^n\mathbb Z)|
=3\cdot2^{3n-2}$. The Levi determinant has two possible
signs, and the symmetric unipotent subgroup has
$2^{3n}$ elements. Hence
$|P_n^{\mathrm{int}}|=3\cdot2^{6n-1}$.

Multiplying \eqref{eq:direct-A-count} and
\eqref{eq:direct-T-count}, and using
$\rho_2=s+q_\beta$,
$q_\alpha+q_\beta=M+m$, and
$\mu(M)=2^{M-1-\max(M-3,0)}$, gives
\begin{equation}
|\operatorname{Stab}_{P_n^{\mathrm{int}}}(\Lambda_D)|
=2^{3L+6t+s+M+m-\max(M-3,0)-\epsilon}.
\end{equation}
It follows from orbit--stabilizer that
\begin{equation}
|\operatorname{Orb}(\Lambda_D)|
=3\cdot2^{3L-s-1-M-m+\max(M-3,0)+\epsilon}.
\label{eq:direct-orbit-size}
\end{equation}
Every primitive form in this stratum is congruent,
by a determinant-one odd-pivot change of basis, to
$\operatorname{diag}(a,2^sb)$ with $a,b$ odd.
The stabilizer count depends only on $L,t,s$, not on
these units. Thus all orbits in the stratum have the
same size.
To count the forms in the stratum, first fix the
reduction $\operatorname{diag}(1,0)$ modulo $2$.
A lift has the form
$\begin{pmatrix}x&y\\y&z\end{pmatrix}$, with $x$ odd
and $y$ even. There are $2^{L-1}$ choices each for
$x$ and $y$. For each such pair, the map
$z\mapsto xz-y^2$ is a bijection modulo $2^L$,
so requiring the determinant to have exact valuation
$s$ leaves $2^{L-s-1}$ choices for $z$.
The other two nonzero rank-one symmetric reductions
have the same number of lifts, since
$\operatorname{SL}_2(\mathbb F_2)$ acts transitively
on them and every element of this group lifts to
$\operatorname{SL}_2(\mathbb Z/2^L\mathbb Z)$.
Thus the number of primitive matrices $Q_0$ in this
stratum is
$3\cdot2^{3L-s-3}$.
Dividing this by \eqref{eq:direct-orbit-size} proves
\eqref{eq:two-scale-count}.

\smallskip
\noindent\emph{The case $s=L$.}
Now suppose $s=L$, so $D=\operatorname{diag}(a,0)$.
For $A=\begin{pmatrix}p&q\\r&u\end{pmatrix}$, we have
$H=A^tDA=a\begin{pmatrix}p^2&pq\\pq&q^2\end{pmatrix}$.
Reduction of the stabilizer equation modulo $2$ gives
$p$ odd and $q$ even; invertibility then gives $u$ odd.
The second column of $HTD$ is zero, so comparison with
the second column of $D-H$ forces $pq\equiv0\pmod{2^L}$.
Since $p$ is odd, this is equivalent to
$q\equiv0\pmod{2^L}$. With this condition, the only
remaining nontrivial stabilizer equation is
\[
2^ta^2p^2x\equiv a(1-p^2)\pmod{2^L},
\]
where $x$ is the upper-left entry of $T$.
It is solvable precisely when
$p^2\equiv1\pmod{2^{q_\alpha}}$, and then has
$2^{q_\alpha}$ solutions for $x$. The other two
entries of $T$ are arbitrary. Thus there are
$2^{q_\alpha+2L}$ solutions modulo $2^L$, and
\[
|\mathcal T_D(A)|=2^{q_\alpha+2L+3t}.
\]
There are $\mu(q_\alpha)2^{n-q_\alpha}$ choices for
$p$, $2^t$ choices for $q$ divisible by $2^L$,
$2^n$ choices for $r$, and two choices for
$\delta=\det A$. The determinant equation then
determines $u$. Therefore,
\[
|\mathcal A_D|=\mu(q_\alpha)2^{2n+t-q_\alpha+1}.
\]
Multiplying by the number of stabilizing symmetric
parameters gives
\[
|\operatorname{Stab}_{P_n^{\mathrm{int}}}(\Lambda_D)|
=\mu(q_\alpha)2^{4L+6t+1}.
\]
Orbit--stabilizer consequently yields
\[
|\operatorname{Orb}(\Lambda_D)|
=\frac{3\cdot2^{6n-1}}
{\mu(q_\alpha)2^{4L+6t+1}}
=\frac{3\cdot2^{2L-2}}{\mu(q_\alpha)}.
\]

The determinant-zero stratum contains
$3\cdot2^{2L-2}$ forms: for each of the three
rank-one reductions, the odd pivot and off-diagonal
entry can be chosen freely, while the determinant-zero
condition determines the remaining diagonal entry
uniquely. Every such form is congruent to
$\operatorname{diag}(a,0)$ for an odd unit $a$,
and the stabilizer count is independent of $a$.
Thus all orbits have the displayed common size, and
division gives $N_{e,L}=\mu(q_\alpha)$, proving
\eqref{eq:two-scale-boundary-count}.
\end{proof}

\section{\texorpdfstring{Nondegenerate reductions: the finite $\mathrm{SL}_2$ problem}
{Nondegenerate reductions: the finite SL2 problem}}
\label{sec:nondegenerate}
To complete the orbit count in the rank-zero case, we now
consider the complementary case in which
$\overline{Q_0}$ is nondegenerate. As before, the symmetric
matrices $Q_0$ serve as graph coordinates for the
Lagrangian submodules, and the equivalence relation is
the one induced by the action of the integral Siegel
parabolic $P_n^{\mathrm{int}}$. 

The nondegeneracy of $\overline{Q_0}$ makes $Q_0$ invertible
modulo $2^L$. Passing to the inverse matrix
$R=Q_0^{-1}$ transforms the induced parabolic action into
a combination of translations and ordinary congruence.
We show that this reduces the remaining orbit problem to
a finite congruence classification under
$\mathrm{SL}_2$ over a finite local ring.

For a fixed content exponent $e$, write $Q=2^eQ_0$, where
$Q_0$ is primitive modulo $2^L$ and $L=n-1-e$. The
corresponding Lagrangian submodule is
 $\Lambda_Q
 =
 \{(x,2Qx)=(x,2^{e+1}Q_0x):x\in R_n^2\}$.
The induced action on the graph coordinate is
\begin{equation}
 Q_0'
 =
 A^{-t}Q_0(I_2+2^tTQ_0)^{-1}A^{-1},
 \qquad t=e+1,
\end{equation}
where $A$ is the Levi component of an element of
$P_n^{\mathrm{int}}$ and $T=T^t$ is its symmetric
upper-unipotent parameter. Here $A$ is the reduction of an
integral unimodular matrix, so $\det A=\pm1$.
Since $\overline{Q_0}$ is nondegenerate, $Q_0$ is invertible
modulo $2^L$. We pass to the inverse coordinate
$R=Q_0^{-1}$. This will reduce our orbit counting problem to a finite-ring
congruence problem.

\subsection{The inverse-coordinate action and the finite congruence problem}

All matrices in the following transformation formulas are
initially understood modulo $2^L$. Taking inverses in
\eqref{eq:Q0-induced-action} gives
\begin{equation}
 R'=A(R+2^tT)A^t,
 \qquad A\in\mathrm{GL}_2(\mathbb Z),\quad \det A=\pm1,
 \quad T=T^t.
 \label{eq:inverse-graph-action}
\end{equation}
Equivalently, the two factors act by
\begin{equation}
 m(A):R\longmapsto ARA^t,
 \qquad n_+(T):R\longmapsto R+2^tT.
 \label{eq:levi-action-R}
\end{equation}
Thus the upper-unipotent subgroup acts by translations, and
the Levi acts by ordinary congruence.

Put $r=\min(t,L)$. The translations identify precisely the
symmetric matrices having the same reduction modulo $2^r$:
when $t<L$, every symmetric difference divisible by $2^t$
comes from a choice of $T$, while for $t\geq L$ the
translation is trivial modulo $2^L$. Congruence by $A$
preserves the subgroup of translations, so the remaining
action is congruence on unimodular symmetric matrices over
$\mathbb Z/2^r\mathbb Z$.

Let $\mathcal G_r$ denote the image of the integral Levi in
$\mathrm{GL}_2(\mathbb Z/2^r\mathbb Z)$. It is exactly
\[
 \mathcal G_r=
 \{A\in\mathrm{GL}_2(\mathbb Z/2^r\mathbb Z):
                 \det A\equiv 1\text{ or }-1\pmod{2^r}\}.
\]
Indeed, the reduction map
$\mathrm{SL}_2(\mathbb Z)\to
\mathrm{SL}_2(\mathbb Z/2^r\mathbb Z)$ is surjective; the
determinant-$-1$ coset is obtained by multiplying this image
by $\operatorname{diag}(-1,1)$. The finite orbit problem is
therefore the classification of unimodular symmetric binary
forms under $\mathcal G_r$-congruence. We will construct all
normal forms using determinant-one changes of basis and then
verify that the additional determinant-$-1$ transformations
do not identify distinct normal forms.

For a symmetric bilinear form $B(v,w)=v^t\overline Rw$ on
$\mathbb F_2^2$, call $B$ \emph{alternating} if
$B(v,v)=0$ for every $v$, and \emph{nonalternating}
otherwise. If
$\overline R=\begin{pmatrix}\alpha&\beta\\
\beta&\gamma\end{pmatrix}$, then
$B((x,y)^t,(x,y)^t)=\alpha x+\gamma y$, since
$x^2=x$ and $y^2=y$ in $\mathbb F_2$. Hence the alternating
case is characterized by $\alpha=\gamma=0$; nondegeneracy
then forces $\beta=1$, so its matrix is
$\begin{pmatrix}0&1\\1&0\end{pmatrix}$. In the
nonalternating case choose $v$ with $B(v,v)=1$ and a nonzero
$w\in v^\perp$. Nondegeneracy implies that $(v,w)$ is a
basis and that $B(w,w)=1$, giving the matrix
$\begin{pmatrix}1&0\\0&1\end{pmatrix}$. Thus there are
exactly two types. These types are preserved by change of
basis and by inversion: for a symmetric invertible matrix
$S$ of size two over $\mathbb F_2$, one has
$S^{-1}=\begin{pmatrix}\gamma&\beta\\\beta&\alpha\end{pmatrix}$.

\subsection{Alternating type}

Assume that $\overline R$ is alternating. Then the diagonal
entries of $R$ are even and its off-diagonal entry is odd, so
we may write
$R=\begin{pmatrix}2a&b\\b&2c\end{pmatrix}$ with $b$
odd. For $r=1$ there is only one such form. We therefore
assume $r\geq2$ in the argument below.

\medskip
\noindent
\textit{The extra-bit determinant invariant.}
Although the entries of $R$ are specified modulo $2^r$,
its determinant is well defined modulo $2^{r+1}$. To see
this, changing the representatives amounts to replacing
$a,b,c$ by $a+2^{r-1}u$, $b+2^rv$, and $c+2^{r-1}w$,
respectively. Since $\det R=4ac-b^2$, the change in the
determinant is
$ 2^{r+1}(uc+aw-bv)+2^{2r}(uw-v^2)$,
which is divisible by $2^{r+1}$. We may therefore define
\begin{equation}
 \Delta(R):=\det R=4ac-b^2\pmod{2^{r+1}}.
 \label{eq:alternating-determinant}
\end{equation}
This is the extra-bit feature: the matrix is known modulo
$2^r$, but its determinant retains one additional binary digit.

The invariant $\Delta$ is preserved by $\mathcal G_r$.
Indeed, for an integral lift $\widetilde A$ of an element of
$\mathcal G_r$, we have $\det\widetilde A=\varepsilon+2^ru$
with $\varepsilon\in\{1,-1\}$. Hence
$(\det\widetilde A)^2\equiv1\pmod{2^{r+1}}$, and the identity
$\det(\widetilde A\widetilde R\widetilde A^t)
=(\det\widetilde A)^2\det\widetilde R$ gives
$\Delta(ARA^t)=\Delta(R)$. This also shows that
the determinant-$-1$ part of the Levi preserves the invariant.

\medskip
\noindent
\textit{A quadratic form refinement and a normalized vector.}
Since the diagonal entries of $R$ are even, the expression
$q_R(v)=v^tRv/2$ is well defined modulo $2^{r-1}$ for
$v\in(\mathbb Z/2^r\mathbb Z)^2$: changing a matrix-entry
or vector representative changes the quotient by a multiple
of $2^{r-1}$. It satisfies the polar identity
\begin{equation}
 q_R(v+w)-q_R(v)-q_R(w)=v^tRw
 \pmod{2^{r-1}}.
 \label{eq:alternating-polar-identity}
\end{equation}
Therefore, the polar form of the reduction of $q_R$
modulo $2$ is $\overline R$. Since $\overline R$ is
nondegenerate, this quadratic form cannot vanish identically.
Choose a nonzero $\overline v\in\mathbb F_2^2$ with
$q_R(\overline v)=1$, and lift it to $v$. Then $v$ is
primitive and $q_R(v)$ is odd.

We can normalize this value to $1$ modulo $2^{r-1}$ by
correcting one binary digit at a time. Suppose
$q_R(v)\equiv1\pmod{2^j}$, where $1\leq j<r-1$.
Nondegeneracy of $\overline R$ and primitivity of $v$ give
a vector $w_j$ with $R(v,w_j)$ odd. For
$v'=v+2^jw_j$, the polar identity yields
\[
 q_R(v')-q_R(v)
 =2^jR(v,w_j)+2^{2j}q_R(w_j)
 \equiv2^j\pmod{2^{j+1}}.
\]
Thus replacing $v$ by $v'$ toggles the $j$-th binary digit
of $q_R(v)$ without changing its lower digits. Choosing
between $v$ and $v'$ at each stage, and noting that
primitivity is unchanged, gives
\begin{equation}
 q_R(v)\equiv1\pmod{2^{r-1}},
 \qquad v^tRv\equiv2\pmod{2^r}.
 \label{eq:alternating-normalized-q}
\end{equation}

\medskip
\noindent
\textit{Normal form and uniqueness.}
Complete $v$ to an oriented basis $(v,w)$. In this basis,
$R$ has the form $\begin{pmatrix}2&d\\d&2c\end{pmatrix}$
with $d$ odd. Replacing $w$ by $w+kv$ preserves the
orientation and changes the off-diagonal entry to
$d+2k$ modulo $2^r$. Choose $k$ so that this entry is $1$.
We obtain
\begin{equation}
 R_c=\begin{pmatrix}2&1\\1&2c\end{pmatrix},
 \qquad c\in\mathbb Z/2^{r-1}\mathbb Z.
 \label{eq:alternating-normal-form}
\end{equation}
Thus every alternating-type form has such a representative.
For this form, $\Delta(R_c)=4c-1\pmod{2^{r+1}}$. As $c$
ranges modulo $2^{r-1}$, these are exactly the odd residue
classes congruent to $3$ modulo $4$, each once. Since
$\Delta$ is invariant under the full group $\mathcal G_r$,
different values of $c$ give inequivalent forms, even when
determinant-$-1$ Levi elements are allowed. It follows that
\begin{equation}
 A(r)=2^{r-1}.
 \label{eq:alternating-orbit-count}
\end{equation}
This formula also gives the single alternating class when
$r=1$.

\subsection{Nonalternating type}

Assume now that $\overline R$ is nonalternating. For $r=1$
there is one such class; throughout the following normal-form
argument assume $r\ge2$. There is then a primitive vector of odd norm. Completing it to an
oriented basis gives a matrix
$\begin{pmatrix}a&b\\b&c\end{pmatrix}$ with $a$ odd.
Since $a$ is a unit modulo $2^r$, replacing the second basis
vector $w$ by $w-a^{-1}bv$ eliminates the off-diagonal
entry. Thus there exists a matrix
$A\in\mathrm{SL}_2(\mathbb Z/2^r\mathbb Z)$ such that
\begin{equation}
 ARA^t
 =
 D=
 \begin{pmatrix}
  a&0\\
  0&d
 \end{pmatrix},
 \qquad a,d\text{ odd}.
 \label{eq:nonalternating-diagonal-form}
\end{equation}
Write $\delta=ad\pmod{2^r}$. The determinant is invariant under the full group
$\mathcal G_r$. Indeed, if $R'=ARA^t$ with
$A\in\mathcal G_r$, then
$\det R'=(\det A)^2\det R$. Since
$\det A\equiv\pm1\pmod{2^r}$, we obtain
$(\det A)^2\equiv1\pmod{2^r}$, and hence
$\det R'\equiv\det R\pmod{2^r}$.

\medskip
\noindent
\textit{The odd-norm invariant.}
If $\delta\equiv1\pmod4$, then $a\equiv d\pmod4$.
For a primitive vector $(x,y)^t$, the norm is
$ax^2+dy^2$. It is odd precisely when exactly one of
$x,y$ is odd; hence its residue modulo $4$ is either
$a$ or $d$, and these are equal. Thus every primitive
vector of odd norm has the same norm modulo $4$, and we
may define $\sigma(R)$ to be this common value in
$\{1,3\}$. This definition is independent of the chosen
diagonalization. It is also invariant under $\mathcal G_r$,
since an invertible change of basis permutes the primitive
vectors and preserves their corresponding norm values.

If $\delta\equiv3\pmod4$, the diagonal entries have opposite
residues modulo $4$, so odd primitive norms can have either
residue and there is no corresponding invariant $\sigma$.
In this case the entries can be interchanged by the
determinant-one matrix $\begin{pmatrix}0&1\\-1&0\end{pmatrix}$;
we may therefore arrange that $a\equiv1\pmod4$.

\medskip
\noindent
\textit{Normalizing the odd norm.}
We use a simple lifting observation. Suppose $a,d$ are odd
and $\eta\in\{1,3\}$ satisfies $a\equiv\eta\pmod4$.
Then there is a primitive vector $(x,y)^t$, with $x$ odd
and $y$ even, such that
$ax^2+dy^2\equiv\eta\pmod{2^r}$. For $r=2$, take
$(x,y)=(1,0)$. For $r\geq3$, start with $x=1$ and
choose $y=0$ or $2$ so that the norm is $\eta$ modulo
$8$; these two choices differ in norm by $4d\equiv4\pmod8$.
Suppose next that the norm has been normalized modulo
$2^j$, with $j\geq3$. Replacing $x$ by
$x+\varepsilon2^{j-1}$, where $\varepsilon\in\{0,1\}$,
changes the norm by
\[
 a(x+\varepsilon2^{j-1})^2-ax^2
 \equiv a\varepsilon2^jx\pmod{2^{j+1}}.
\]
Because $a$ and $x$ are odd, this toggles the next binary
digit. Iterating up to modulus $2^r$ proves the assertion;
$x$ remains odd throughout, so the vector stays primitive.

\medskip
\noindent
\textit{Normal forms and uniqueness.}
If $\delta\equiv1\pmod4$, take $\eta=\sigma(R)$; then
$a\equiv\eta\pmod4$, and the lifting observation gives a
primitive vector of norm $\eta$ modulo $2^r$. If
$\delta\equiv3\pmod4$, first interchange the diagonal
entries if necessary so that $a\equiv1\pmod4$, and apply
the same observation with $\eta=1$. In either case, complete
the resulting vector to an oriented basis and eliminate the
off-diagonal entry using the odd pivot $\eta$. We obtain
\begin{equation}
 D_{\delta,\eta}=
 \begin{pmatrix}
  \eta&0\\0&\eta^{-1}\delta
 \end{pmatrix},
 \qquad
 \eta=\begin{cases}
       \sigma(R),&\delta\equiv1\pmod4,\\
       1,&\delta\equiv3\pmod4.
      \end{cases}
 \label{eq:nonalternating-normal-form}
\end{equation}
The determinant distinguishes different values of $\delta$.
When $\delta\equiv1\pmod4$, the invariant $\sigma$ distinguishes
the two choices $\eta=1,3$; when $\delta\equiv3\pmod4$,
there is only one form for each determinant. These invariants
are preserved by $\mathcal G_r$, so the normal forms remain
pairwise inequivalent under the full integral-Levi action.
For $r=1$ there is one nonalternating class. For $r\geq2$,
there are $2^{r-2}$ odd values of $\delta$ congruent to $1$
modulo $4$, each giving two classes, and $2^{r-2}$ values
congruent to $3$ modulo $4$, each giving one class. Hence
\begin{equation}
 B(r)=
 \begin{cases}
  1,&r=1,\\[2pt]
  3\cdot2^{r-2},&r\geq2.
 \end{cases}
 \label{eq:nonalternating-orbit-count}
\end{equation}

The normal-form constructions used only determinant-one
changes of basis, while the invariants separating the forms
are preserved by every element of $\mathcal G_r$. Thus the
$\mathcal G_r$-orbits induced by the integral Levi are exactly
the $\mathrm{SL}_2(\mathbb Z/2^r\mathbb Z)$-orbits. This
justifies the finite $\mathrm{SL}_2$ description without a
separate determinant-$-1$ isometry argument.

\subsection{The rank-zero case: finite-sum formula and initial values}
\label{subsec:rankzero-total}

We now combine the singular and nondegenerate reductions to
obtain the total number of orbits in the rank-zero case.
Let $\mathcal R_n$ denote the contribution from matrices
with singular reduction, as computed in
Theorem~\ref{thm:count}.

For $1\le j\le n-1$, put
$r_n(j)=\min(j,n-j)$. For $t,u\ge1$ with
$t+u\le n-1$, define
\[
 q_t=r_n(t),\qquad q_u=r_n(u),\qquad
 M_{t,u}=\max(q_t,q_u),\qquad
 m_{t,u}=\min(q_t,q_u),
\]
and set $s=n-t-u$ and
$\epsilon_{t,u}=\mathbf 1_{\{s<\min(M_{t,u},3)\}}$.
Reindexing the singular contribution by $t=e+1$ and
$u=L-s$, the boundary case $s=L$ and the cases
$1\le s<L$ give, respectively,
\begin{equation}
\begin{aligned}
\mathcal R_n
={}\sum_{t=1}^{n-1}\mu(r_n(t)) \, 
+ \sum_{\substack{t,u\ge1\\t+u\le n-1}}
\frac{2^{q_t-1}2^{q_u-1}}
 {2^{\max(M_{t,u}-3,0)+\epsilon_{t,u}}}.
\end{aligned}
\label{eq:rankzero-finite-sum}
\end{equation}
Here the first sum accounts for the boundary case, while
the second accounts for matrices with nonzero determinant
modulo $2^L$.

It remains to sum the alternating and nonalternating
contributions from the nondegenerate reductions. Recall
that, at content exponent $e$, these contributions are
$A(r_e)=2^{r_e-1}$ and
$B(r_e)$, respectively, where
$r_e=\min(e+1,n-1-e)$ and
\[
 B(r)=
 \begin{cases}
 1,&r=1,\\
 3\cdot2^{r-2},&r\ge2.
 \end{cases}
\]
Summing over $0\le e\le n-2$ gives
\begin{equation}
A_n=
\begin{cases}
0,&n=1,\\
1,&n=2,\\
2^{m+1}-2,&n=2m+1 \ge3,\\
3\cdot2^{m-1}-2,&n=2m\ge4,
\end{cases}
\qquad
B_n=
\begin{cases}
0,&n=1,\\
1,&n=2,\\
3\cdot2^m-4,&n=2m+1 \ge3,\\
9\cdot2^{m-2}-4,&n=2m\ge4.
\end{cases}
\label{eq:nondegenerate-total-contributions}
\end{equation}

Finally, the zero graph contributes one additional orbit.
Combining all four contributions, we obtain
\begin{equation}
Z_0(2^n)=1+\mathcal R_n+A_n+B_n.
\label{eq:rankzero-total}
\end{equation}
Thus in the rank-zero case the contribution  for every $n$ is determined
by the explicit finite sum
\eqref{eq:rankzero-finite-sum} and the closed expressions
\eqref{eq:nondegenerate-total-contributions}.

\section{The rank-one Lagrangian stratum}
\label{sec:rank-one-lagrangian}

A rank-one reduction is neither the standard submodule $E$ nor a submodule
transverse to $E$. The reference plane $\Lambda_1=\langle e_1,f_2\rangle$
is the intermediate position. Conjugating by the matrix $W$, displayed below, turns
its stabilizer into a triangular group. Its lower symmetric translations eliminate two
entries of the graph matrix, leaving a single even parameter $x$. The
remaining task then becomes a one-variable valuation-shell stabilizer
problem.

Let $E=\langle e_1,e_2\rangle$ and
$F=\langle f_1,f_2\rangle$ be the standard complementary Lagrangian
submodules.
The parabolic $P_n$ acts transitively on the Lagrangian planes
$\bar\Lambda\subset\mathbb F_2^4$ with
$\dim(\bar\Lambda\cap\bar E)=1$. Indeed, a Levi element first sends the
intersection line to $\langle e_1\rangle$. The second generator of
$\bar\Lambda$ is then of the form $f_2+xe_2$ modulo $\langle e_1\rangle$,
and an upper unipotent with its $(2,2)$ entry equal to $x$ removes $x$.
We may therefore use the reference plane
\[
 \Lambda_1=\langle e_1,f_2\rangle
\]
and compute the orbits of its reduction stabilizer on the Lagrangian
graph chart around this plane.
Choose the symplectic matrix
\[
 W=\begin{pmatrix}
 1&0&0&0\\ 0&0&0&-1\\ 0&0&1&0\\ 0&1&0&0
 \end{pmatrix},
 \qquad W E=\Lambda_1.
\]
Write an element of the full parabolic as $p=m(A)n_+(B)$, with
\[
 A=\begin{pmatrix}a&b\\c&d\end{pmatrix},\qquad
 B=\begin{pmatrix}u&v\\v&w\end{pmatrix},\qquad
 \Delta=ad-bc.
\]
A direct reduction modulo $2$ shows that $p$ stabilizes $\bar\Lambda_1$
if and only if $c$ and $w$ are even. Here is the calculation. The plane
$\bar\Lambda_1$ is spanned by $e_1$ and $f_2$. The image of $e_1$ under
$p$ is $ae_1+ce_2$, so it lies in $\bar\Lambda_1$ precisely when
$c=0$ modulo $2$. The image of $f_2$ has upper coordinates equal to
the second column of $AB$ and lower coordinates equal to the second
column of $A^{-t}$:
\[
 p f_2=(av+bw)e_1+(cv+dw)e_2
       -\frac{c}{\Delta}f_1+\frac{a}{\Delta}f_2.
\]
Once $c=0$ modulo $2$, the coefficient of $f_2$ is a unit and the
coefficient of $e_2$ reduces to $dw$. Since $d$ is a unit, the image
lies in $\bar\Lambda_1$ exactly when $w=0$ modulo $2$. This gives the
claimed two congruence conditions.
For such an element, the conjugate
$W^{-1}pW$ has the exact factorization
\[
 W^{-1}pW=n_-(C_1)m(A_1)n_+(B_1),
\]
where
\begin{align*}
 A_1=\begin{pmatrix}a&av+bw\\0&a/\Delta\end{pmatrix},
 B_1&=\begin{pmatrix}
 u+2bv/a+b^2w/a^2&-b/a\\-b/a&0
 \end{pmatrix},
 C_1=\begin{pmatrix}
 0&-c/a\\-c/a&-w\Delta^2/a^2
 \end{pmatrix}.
\end{align*}
All denominators are units. Conversely, these formulae range over all
triples with $A_1$ upper triangular and invertible, $B_1$ symmetric with
$(B_1)_{22}=0$, and $C_1$ symmetric and even with $(C_1)_{11}=0$.
Thus they describe the full reduction-stabilizer, not merely a subgroup.

The factorization can be checked efficiently by multiplying in the
order displayed. In general,
\[
 n_-(C)m(A)n_+(B)
 =\begin{pmatrix}
 A&AB\\CA&CAB+A^{-t}
 \end{pmatrix}.
\]
Thus the upper-left block determines $A$, the lower-left block then
determines $C$, and the upper-right block determines $B$. The remaining
lower-right block is forced by the symplectic condition. This is the
calculation behind the expressions above. The restrictions on the
three factors encode the fact that the original matrix stabilizes the
chosen plane only after reduction modulo $2$; it need not stabilize
$\Lambda_1$ exactly over $R_n$.

For $P_n^{\mathrm{int}}$ we have $\Delta=\sigma\in\{1,-1\}$.
Therefore the conjugated stabilizer consists exactly of
\[
 A_1=\begin{pmatrix}a&b_1\\0&\sigma a\end{pmatrix},\qquad
 B_1=\begin{pmatrix}u_1&v_1\\v_1&0\end{pmatrix},\qquad
 C_1=\begin{pmatrix}0&c_1\\c_1&d_1\end{pmatrix},
\]
where $a$ is odd, $\sigma\in\{1,-1\}$, $b_1,u_1,v_1$ are arbitrary,
and $c_1,d_1$ are
even. Conversely, every such triple occurs. Given these parameters,
set
\[
 b=-av_1,\quad w=-a^2d_1,\quad c=-ac_1,\quad
 v=b_1/a-a^2v_1d_1,
\]
\[
 u=u_1-2bv/a-b^2w/a^2,\qquad d=(\sigma+bc)/a.
\]
Then $ad-bc=\sigma$, $c,w$ are even, and substitution recovers
$A_1,B_1,C_1$. Thus this is the full reduction stabilizer for the
integral parabolic.
On the graph chart $S\in2\operatorname{Sym}_2(R_n)$, its action is
\begin{equation}
 S'=C_1+A_1^{-t}S(I_2+B_1S)^{-1}A_1^{-1}.
 \label{eq:rankone-action}
\end{equation}
Because $c_1,d_1$ are arbitrary even entries, every orbit has a
representative
\[
 S_x=\begin{pmatrix}x&0\\0&0\end{pmatrix},\qquad x\in2R_n.
\]
For $S=S_x$, direct multiplication gives
\[
S_x(I_2+B_1S_x)^{-1}
 =\begin{pmatrix}x/(1+u_1x)&0\\0&0\end{pmatrix}.
\]
Therefore, the upper-left entry of $S'$ is
$x/[a^2(1+u_1x)]$: it is unaffected by $C_1$, since $(C_1)_{11}=0$,
and is independent of $b_1,v_1,c_1,d_1,\sigma$. Thus, if two slice
representatives lie in the same orbit, their parameters are related by
the scalar transformation below. Conversely, every scalar transformation
is realized by taking $\sigma=1$ and $b_1=v_1=c_1=d_1=0$.
The remaining entries can be restored to zero by the available lower
symmetric translations. Hence the scalar action describes exactly the
orbit equivalence on the slice, not merely a quotient of it. The
parameters $a$ (odd) and $u_1$ are independent and arbitrary. Thus the
rank-one orbit problem is the action on $2R_n$ given by
\begin{equation}
 f_{a,u}(x)=\frac{x}{a^2(1+ux)},
 \qquad a\in R_n^\times,\quad u\in R_n.
 \label{eq:rankone-scalar-action}
\end{equation}

\paragraph{The scalar stabilizer.}
The transformations $f_{a,u}$ form a group. Indeed,
\[
 f_{a_2,u_2}\circ f_{a_1,u_1}
 =f_{a_1a_2,\,u_1+a_1^{-2}u_2},
\]
and the inverse of $f_{a,u}$ is $f_{a^{-1},-a^2u}$. We may therefore
use the parameter group
\[
 \mathcal G_n=R_n^\times\times R_n,
 \qquad |\mathcal G_n|=2^{n-1}2^n=2^{2n-1}.
\]
This action need not be faithful; orbit--stabilizer applies to the
parameter group itself.

Fix $x\ne0$, write $v=v_2(x)$ and $x=2^v\xi$ with $\xi$ odd, and put
$q=n-v$. The stabilizer condition $f_{a,u}(x)=x$ is equivalent to
\begin{equation}
 a^2(1+ux)\equiv1\pmod{2^q}.
 \label{eq:rankone-stabilizer-condition}
\end{equation}
If $q\le v$, then $x\equiv0\pmod{2^q}$, so this reduces to
$a^2\equiv1\pmod{2^q}$ and $u$ is arbitrary. There are
$\mu(q)2^{n-q}$ choices of $a$ modulo $2^n$ and $2^n$ choices of
$u$. If $v<q$, reduction first gives
$a^2\equiv1\pmod{2^v}$, with $\mu(v)2^{n-v}$ choices for $a$.
For each such $a$, the congruence for $u$ determines it uniquely
modulo $2^{q-v}$, leaving $2^{n-q+v}$ lifts modulo $2^n$.
Thus in both cases
\begin{equation}
 |\operatorname{Stab}_{\mathcal G_n}(x)|
 =\mu(\min(v,q))\,2^{2n-q}.
 \label{eq:rankone-stabilizer-size}
\end{equation}
By orbit--stabilizer,
\begin{equation}
 |\operatorname{Orb}(x)|
 =\frac{2^{q-1}}{\mu(\min(v,q))}.
 \label{eq:rankone-orbit-size}
\end{equation}
There are exactly $2^{q-1}$ residues of valuation $v$ in $R_n$.
Since the stabilizer formula depends only on $v$, every orbit in that
valuation shell has the same size. Dividing the shell cardinality by
\eqref{eq:rankone-orbit-size}, we find that the number of orbits in the shell is
$\mu(\min(v,n-v))$.
This proves the rank-one count by a direct stabilizer calculation,
without classifying unit-square cosets.

\begin{theorem}[Rank-one Lagrangian stratum]
\label{thm:rank-one-lagrangian}
For every $n\ge1$, the number $C_{0,1}(2^n)$ of
zero-dimensional cusp orbits represented by
$\Lambda\in\mathcal L_n$ with
$\redrank(\Lambda)=1$ is
\begin{equation}
 C_{0,1}(2^n)=1+\sum_{\ell=0}^{n-2}
 \mu\!\left(\min(\ell+1,n-\ell-1)\right)
 =1+\sum_{\ell=0}^{n-2}2^{\min(2,\ell,n-2-\ell)}.
 \label{eq:rank-one-count}
\end{equation}
The sum is empty for $n=1$. In particular,
$C_{0,1}(2^n)=4n-13$ for $n\ge5$.
\end{theorem}

\begin{proof}
The value $x=0$ gives one orbit. For $x\ne0$, let
$v=v_2(x)\in\{1,\ldots,n-1\}$ and $q=n-v$. The scalar parameter
group $\mathcal G_n$ has order $2^{2n-1}$, and
\eqref{eq:rankone-stabilizer-size} gives the stabilizer size
$\mu(\min(v,q))2^{2n-q}$. Hence each orbit in the valuation-$v$
shell has size $2^{q-1}/\mu(\min(v,q))$. The shell itself contains
$2^{q-1}$ elements, so it consists of exactly
$\mu(\min(v,n-v))$ orbits. Summing over $v$ and adding the zero
orbit gives
\[
 C_{0,1}(2^n)=1+\sum_{v=1}^{n-1}\mu(\min(v,n-v)),
\]
which is the formula in \eqref{eq:rank-one-count} after writing $v=\ell+1$.
\end{proof}

The first values are
\[
 C_{0,1}(2^n)=1,2,3,5,7,11,15,19
 \qquad (n=1,\ldots,8).
\]

\section{The rank-two Lagrangian stratum}
\label{sec:rank-two-lagrangian}

A Lagrangian submodule $\Lambda$ satisfies
$\redrank(\Lambda)=2$ precisely when its reduction
is transverse to $\bar E$. Such a
submodule is therefore a graph over the opposite
Lagrangian submodule $F$. The graph is represented by a
symmetric matrix, and the upper-unipotent subgroup acts
on this matrix by translations. Since every symmetric
matrix modulo $2^n$ lifts to an integral symmetric
matrix, these translations belong to $P_n^{\mathrm{int}}$.
We show that this makes the entire rank-two stratum a
single orbit.

Let $\Lambda\in\mathcal L_n$ satisfy
$\redrank(\Lambda)=2$, and choose a basis matrix
$\binom{A}{C}$ for $\Lambda$.
The condition $\redrank(\Lambda)=2$ says that
$\bar C$ is invertible
over $\mathbb F_2$. Since $R_n$ is local, $C$ is
invertible over $R_n$. Hence, putting $X=AC^{-1}$, we
can write uniquely $\Lambda=\Lambda_X$, where
\[ \Lambda_X=\{(Xy,y):y\in R_n^2\}. \]

The isotropy condition $A^tC=C^tA$, after multiplication
on the left by $C^{-t}$ and on the right by $C^{-1}$,
gives $C^{-t}A^t=AC^{-1}$. Thus $X^t=X$, so $X$ is
symmetric. Conversely, every symmetric matrix
$X\in\operatorname{Sym}_2(R_n)$ defines a Lagrangian
direct summand transverse to $E$. Hence, the
rank-two stratum is parametrized by
$\operatorname{Sym}_2(R_n)$.
The upper-unipotent element
\[n_+(B)=\begin{pmatrix}I_2&B\\0&I_2\end{pmatrix},\]
where $B=B^t$, acts on the graph by
$n_+(B)\binom{X}{I_2}=\binom{X+B}{I_2}$.
In particular, taking $B=-X$ gives
$n_+(-X)\Lambda_X=F$.

Finally, since $X$ is symmetric over $R_n$, it has an
integral symmetric lift $\widetilde X$. The matrix
$n_+(-\widetilde X)$ belongs to the integral Siegel
parabolic, and its reduction modulo $2^n$ is $n_+(-X)$.
Thus $n_+(-X)\in P_n^{\mathrm{int}}$.
It follows that every Lagrangian submodule in the
rank-two stratum is equivalent under
$P_n^{\mathrm{int}}$ to $F$. Hence this stratum
consists of a single orbit, and
$C_{0,2}(2^n)=1$.

\section{The full dyadic zero-dimensional cusp count}
\label{sec:full-cusp-count}

\paragraph{The assembly step.}
The reduction-rank invariant is preserved by the action, so the three
orbit counts add without overlap. Rank zero contributes the finite sum from the singular stabilizer count
and the nondegenerate binary-form analysis, rank one contributes the
scalar-stabilizer count, and rank two contributes one.

The three reduction-rank strata are disjoint and exhaustive. Combining the
rank-zero formula with Theorems~\ref{thm:rank-one-lagrangian} and the
rank-two calculation gives the following all-exponent result.

\begin{theorem}[Dyadic zero-dimensional cusp count]
\label{thm:full-dyadic-count}
For every $n\ge0$, put $c_2(n)=C_0(2^n)$, with
$c_2(0)=C_0(1)=1$. Then
\[
\displaystyle
 c_2(n)=\begin{cases}
 2^{n+1}-1,
     &0\le n\le2,\\[1mm]
 2^n+6-2\delta_{n,3}+\delta_{n,4},
     &3\le n\le6,\\[1mm]
 (137-23(-1)^n)2^{\lfloor n/2\rfloor-3}-48,
     &n\ge7,
 \end{cases}
\]
where $\delta_{i,j}$ is the Kronecker delta.
More precisely, for every $n\ge1$,
\[
 C_0(2^n)=Z_0(2^n)+C_{0,1}(2^n)+1,
\]
where $Z_0(2^n)$ is the contribution of the rank-zero case and is
given by \eqref{eq:rankzero-total}, with its terms specified in
\eqref{eq:rankzero-finite-sum} and
\eqref{eq:nondegenerate-total-contributions},
$C_{0,1}(2^n)$ is the rank-one contribution given by
Theorem~\ref{thm:rank-one-lagrangian}, and the final $1$
is the rank-two contribution.
\end{theorem}
\begin{proof}
The value $c_2(0)=1$ is immediate. For $1\le n\le6$,
direct evaluation of \eqref{eq:rankzero-total}, using
\eqref{eq:rankzero-finite-sum} and
\eqref{eq:nondegenerate-total-contributions}, together with
the rank-one and rank-two contributions, gives
\[
(c_2(1),\ldots,c_2(6))=(3,7,12,23,38,70).
\]
These values agree with the first two branches of the stated formula.

It remains to establish the closed expressions for larger $n$. To avoid
confusing these scalar sums with the parabolic group $P_n$, write
$\mathcal D_n$ for the $s=L$ boundary contribution and
$\mathcal P_n$ for the contribution from $1\le s<L$ in
\eqref{eq:rankzero-finite-sum}. Thus
$\mathcal R_n=\mathcal D_n+\mathcal P_n$, with
$\mathcal D_n=\sum_{t=1}^{n-1}\mu(r_n(t))$. Put
\[
 U(q)=\begin{cases}
 2,&q=1,\\
 5\cdot2^{q-2},&q\ge2,
 \end{cases}
 \qquad V(q)=U(q)+2\mu(q).
\]
For effective modulus exponent $q$, the alternating contribution is
$2^{q-1}$, while the nonalternating contribution is $1$ for $q=1$
and $3\cdot2^{q-2}$ for $q\ge2$; their sum is $U(q)$. Since the
rank-one stratum contributes $1+\mathcal D_n$ and the rank-zero case
contains $1+\mathcal D_n+\mathcal P_n$ together with the two
alternating and nonalternating unimodular contributions,
the three reduction-rank strata
combine to give
\begin{equation}
 c_2(n)=3+\sum_{t=1}^{n-1}V(r_n(t))+\mathcal P_n.
 \label{eq:closed-shell-sum}
\end{equation}

The direct stabilizer formula evaluates the contribution from $1\le s<L$.
To obtain the closed local formula, we group the resulting weights by
effective modulus exponent. Put $t=e+1$ and
$u=L-s=n-t-s$. In the present range $1\le s<L$, we have
$t,u\ge1$ and $t+u\le n-1$. Set
\[
 \alpha=r_n(t),\qquad \beta=r_n(u),\qquad
 k=\max(\alpha,\beta),\qquad \ell=\min(\alpha,\beta).
\]
Then $q_\alpha=\alpha$, $q_\beta=\beta$, and Theorem~\ref{thm:count} gives
\[
 N_{e,s}
 =\frac{2^{\alpha+\beta-2}}
 {2^{\max(k-3,0)+\epsilon(s,k)}}
 =H(\alpha,\beta)\,2^{-\epsilon(s,k)},
\]
where
\[
H(\alpha,\beta)=2^{\ell-1+\min(k-1,2)}
=\begin{cases}
1,&k=1,\\
2^\ell,&k=2,\\
2^{\ell+1},&k\ge3.
\end{cases}
\]
Thus the direct stabilizer count gives a weighted contribution for each
exponent pair $(\alpha,\beta)$. We now group these pairs by the single integer
$k$. Let $b_k$ denote the total weight in the $k$-th shell before the
factor $2^{-\epsilon}$ is applied.

For odd $n=2m+1$, every exponent $1,\ldots,m$ has two representatives
under $t\mapsto n-t$. If $\alpha\ne\beta$, exactly two of the four ordered
representative pairs satisfy $t+u\le n-1$; if $\alpha=\beta$, exactly one
does. Therefore
\[
b_k=H(k,k)+4\sum_{j=1}^{k-1}H(j,k).
\]
In particular,
\[
b_1=1,\qquad b_2=12,\qquad
b_k=5\cdot2^{k+1}-16\quad(k\ge3).
\]
For even $n=2m$, the same formula holds for $k<m$. The midpoint
exponent $m$ has only one representative, and $(m,m)$ is not
admissible because $t+u=2m$ would give $s=0$. Hence
\[
b_m=2\sum_{j=1}^{m-1}H(j,m)=2^{m+2}-8.
\]

It remains to account for the correction $\epsilon(s,k)$ in the Levi
stabilizer count. It is nonzero only in the following two situations:
\[
(s,k)=(1,k),\quad k\ge2;
\qquad
(s,k)=(2,k),\quad k\ge3.
\]
In either situation, the square-root congruence for the first column of
the Levi matrix forces one additional parity condition on its second
entry. This halves the contribution of the corresponding exponent
pair. Thus the total loss in a shell is one half of the sum of its
$H$-weights on the corresponding slices $s=1$ and $s=2$.

For $n=2m+1$, the pairs of exponent values $(\alpha,\beta)$ on the slices
$s=1$ and $s=2$ are respectively
\[
(j,j+1)\ \text{twice }(1\le j<m),\quad (m,m)\ \text{once},
\]
and
\[
(j,j+2)\ \text{twice }(1\le j\le m-2),\quad
(m-1,m)\ \text{twice}.
\]
For $n=2m$, they are respectively
\[
(j,j+1)\ \text{twice }(1\le j<m),
\]
and
\[
(j,j+2)\ \text{twice }(1\le j\le m-2),\quad
(m-1,m-1)\ \text{once}.
\]
Assigning these half-weight losses to the shell $k=\max(\alpha,\beta)$ gives
the following one-dimensional shell tables. For an interior shell,
\[
 c_k=H(k-1,k)+H(k-2,k)=2^k+2^{k-1}=3\cdot2^{k-1}.
\]
At the two midpoint shells the representative multiplicities change:
for odd $n=2m+1$,
\[
 c_m=2H(m-1,m)+H(m-2,m)+\frac12H(m,m)
     =7\cdot2^{m-1},
\]
whereas for even $n=2m$,
\[
\begin{aligned}
 c_{m-1}&=H(m-2,m-1)+H(m-3,m-1)
          +\frac12H(m-1,m-1)       =5\cdot2^{m-2},\\
 c_m&=H(m-1,m)+H(m-2,m)=3\cdot2^{m-1}.
\end{aligned}
\]
Write $p_k=b_k-c_k$ for the contribution after the stabilizer-count correction.
\smallskip
\noindent For odd $n=2m+1$ with $m\ge3$,
\[
\begin{array}{c|c|c|c}
k&b_k&c_k&p_k\\ \hline
1&1&0&1\\
2&12&2&10\\
3\le k\le m-1&5\cdot2^{k+1}-16&3\cdot2^{k-1}&17\cdot2^{k-1}-16\\
k=m&5\cdot2^{m+1}-16&7\cdot2^{m-1}&13\cdot2^{m-1}-16
\end{array}
\]
For even $n=2m$ with $m\ge4$,
\[
\begin{array}{c|c|c|c}
k&b_k&c_k&p_k\\ \hline
1&1&0&1\\
2&12&2&10\\
3\le k\le m-2&5\cdot2^{k+1}-16&3\cdot2^{k-1}&17\cdot2^{k-1}-16\\
k=m-1&5\cdot2^m-16&5\cdot2^{m-2}&15\cdot2^{m-2}-16\\
k=m&2^{m+2}-8&3\cdot2^{m-1}&5\cdot2^{m-1}-8
\end{array}
\]
These tables reduce the contribution from $1\le s<L$ to a single
geometric sum over the maximal effective modulus exponent:
\begin{align*}
\mathcal P_{2m+1}
&=1+10+\sum_{k=3}^{m-1}(17\cdot2^{k-1}-16)
  +(13\cdot2^{m-1}-16)\\
&=15\cdot2^m-16m-25,
\qquad m\ge3,\\[2mm]
\mathcal P_{2m}
&=1+10+\sum_{k=3}^{m-2}(17\cdot2^{k-1}-16)
  +(15\cdot2^{m-2}-16)+(5\cdot2^{m-1}-8)\\
&=21\cdot2^{m-1}-16m-17,
\qquad m\ge4.
\end{align*}
We can combine the shell contributions with the remaining strata in a
way that separates the common interior from the midpoint boundary.
Recall that
\[
V(q)=\begin{cases}
4,&q=1,\\
9,&q=2,\\
5\cdot2^{q-2}+8,&q\ge3.
\end{cases}
\]
After adding the rank-one and rank-two contributions, the first two
exponent shells and the rank-two orbit contribute $3+9+28=40$.
For either parity, every interior shell $3\le k\le m-2$, where
$m=\lfloor n/2\rfloor$, contributes $22\cdot2^{k-1}$. Only the
terminal block depends on the parity: for $n=2m+1$ it consists of
the shells $k=m-1,m$ and contributes
\[
22\cdot2^{m-2}+18\cdot2^{m-1}=58\cdot2^{m-2};
\]
for $n=2m$ the two midpoint shells contribute
\[
20\cdot2^{m-2}+15\cdot2^{m-2}=35\cdot2^{m-2}.
\]
Thus, for $m\ge4$ and $\delta\in\{0,1\}$,
\[
c_2(2m+\delta)
=40+\sum_{k=3}^{m-2}22\cdot2^{k-1}
 +(35+23\delta)2^{m-2}.
\]
For the interior shells, the finite geometric sum is
\[
\sum_{k=3}^{m-2}22\cdot2^{k-1}
=88\sum_{j=0}^{m-5}2^j
=88(2^{m-4}-1)
=22\cdot2^{m-2}-88,
\]
where the sum is empty when $m=4$. Substitution yields the single
parity-indexed expression
\[
 c_2(2m+\delta)=(57+23\delta)2^{m-2}-48,
 \qquad m\ge4,\quad \delta\in\{0,1\}.
\]
Equivalently, the entire stable tail, including $n=7$, can be written
without a separate parity case as
\[
 c_2(n)=(137-23(-1)^n)2^{\lfloor n/2\rfloor-3}-48,
 \qquad n\ge7.
\]
The shell summation above starts at $m=4$, so it proves the displayed
parity formula directly for $n\ge8$. The remaining endpoint $n=7$
is obtained by direct evaluation of \eqref{eq:closed-shell-sum},
which gives $c_2(7)=112$ and agrees with the same closed expression.
The two-step recurrence
\[
c_2(n+2)=2c_2(n)+48,\qquad n\ge7,
\]
then follows from the parity-indexed formula, with initial values
$c_2(7)=112$ and $c_2(8)=180$.
\end{proof}

The first few values of the three contributions and their
sum are displayed in Table~\ref{tab:dyadic-rank-decomposition}.

\begin{table}[ht]
\centering
\caption{Decomposition of the dyadic zero-dimensional cusp count
according to reduction rank.}
\label{tab:dyadic-rank-decomposition}
\begin{tabular}{c|rrrrrrrrrrrr}
\toprule
$n$&1&2&3&4&5&6&7&8&9&10&11&12\\
\midrule
$Z_0(2^n)$
&1&4&8&17&30&58&96&160&248&380&560&828\\
$C_{0,1}(2^n)$
&1&2&3&5&7&11&15&19&23&27&31&35\\
$C_{0,2}(2^n)$
&1&1&1&1&1&1&1&1&1&1&1&1\\
\midrule
$C_0(2^n)$
&3&7&12&23&38&70&112&180&272&408&592&864\\
\bottomrule
\end{tabular}
\end{table}

\section{Multiplicativity and the cusp count at every level}
\label{sec:multiplicativity}

The Chinese remainder theorem identifies the finite symplectic module
at level $N$ with the product of its prime-power components. The same
is true of its Lagrangian submodules. There is, however, a small group-
theoretic issue: the image of the integral Levi subgroup has one global
determinant sign, whereas the product of the local determinant-$\pm1$
subgroups allows independent signs. We show that this distinction does
not affect the orbit sets. The key input is that every local Lagrangian
submodule has a stabilizer in the full Siegel parabolic with Levi
determinant $-1$.

For $R=\mathbb Z/p^a\mathbb Z$, write $P(R)$ for the Siegel parabolic,
$P^1(R)$ for the subgroup whose Levi block has determinant $1$, and
$P^{\pm}(R)$ for the subgroup whose Levi determinant is $1$ or $-1$.
As in Section~\ref{sec:finite-quotient}, let $\mathcal L(R)$ denote the
set of Lagrangian submodules of $R^4$.

\begin{lemma}[A determinant-minus-one stabilizer]
\label{lem:reflection-stabilizer}
For every prime $p$, every $a\ge1$, and every
$\Lambda\in\mathcal L(\mathbb Z/p^a\mathbb Z)$, the stabilizer of
$\Lambda$ in $P(\mathbb Z/p^a\mathbb Z)$ contains an element whose
Levi determinant is $-1$.
\end{lemma}

\begin{proof}
Put $R=\mathbb Z/p^a\mathbb Z$, and write $\bar\Lambda$ for the
reduction of $\Lambda$ modulo $p$. We distinguish the three possible
values of $\dim_{\mathbb F_p}(\bar\Lambda\cap\bar E)$.

First suppose that $\bar\Lambda=\bar E$. Then $\Lambda$ is the graph
$\Lambda_S=\{(x,Sx):x\in R^2\}$ of a symmetric matrix
$S\in p\operatorname{Sym}_2(R)$. If $S=0$, the Levi matrix
$D=\operatorname{diag}(-1,1)$ stabilizes $\Lambda$. Otherwise choose
an integral lift of $S$ and write $S=p^cS_0$, where $S_0$ is primitive
over $\mathbb Z_p$. For odd $p$, there is a primitive vector $v$ such
that $q(v)=v^tS_0v$ is a $p$-adic unit. Here $\mathbb Z_p$ denotes
the ring of $p$-adic integers. Indeed, if $q(v)$ were
$p$-divisible for every primitive $v$, polarization would imply that
all entries of $S_0$ were divisible by $p$, contrary to primitivity.
For $p=2$, if $S_0$ is nonalternating modulo $2$, one of the basis
vectors has odd norm. If its reduction is alternating, write
\[
 S_0=\begin{pmatrix}2\alpha&\beta\\
                      \beta&2\gamma\end{pmatrix},
 \qquad \beta\ \text{odd}.
\]
If $\alpha$ or $\gamma$ is odd, take $v=e_1$ or $e_2$, respectively.
If both are even, take $v=e_1+e_2$. In every case in this alternating
subcase, $q(v)=2u$ with $u$ odd. Thus in all cases the reflection
\[
 J_v=I_2-\frac{2}{q(v)}v(v^tS_0)
\]
has entries in $\mathbb Z_p$, satisfies
$J_v^tS_0J_v=S_0$, and has determinant $-1$. The Levi action on the
graph chart is $S\mapsto A^{-t}SA^{-1}$. Taking $A=J_v^{-1}$ therefore
fixes $S$ and gives the required stabilizer.

Next suppose that
$\dim_{\mathbb F_p}(\bar\Lambda\cap\bar E)=0$. Then $\Lambda$ is
transverse to $E$ and can be written as $n_+(T)F$ for a symmetric
matrix $T$. The element $n_+(-T)$ sends $\Lambda$ to $F$, which is
fixed by every Levi element. Hence
$n_+(T)m(D)n_+(-T)$ stabilizes $\Lambda$ and has Levi determinant
$-1$.

It remains to consider the case
$\dim_{\mathbb F_p}(\bar\Lambda\cap\bar E)=1$. The parabolic
$P(\mathbb F_p)$ acts transitively on this stratum: its Levi subgroup
first moves the intersection line to $\langle e_1\rangle$, after which
isotropy forces a second generator to have the form $f_2+t e_2$
modulo that line, and a symmetric upper unipotent removes $t$. The
reduction map from $P(R)$ onto $P(\mathbb F_p)$ is surjective. We may
therefore conjugate by an element of $P(R)$ and assume that
$\bar\Lambda=\langle e_1,f_2\rangle$.
Let
\[
 W=\begin{pmatrix}
 1&0&0&0\\0&0&0&-1\\0&0&1&0\\0&1&0&0
 \end{pmatrix},
 \qquad WE=\langle e_1,f_2\rangle.
\]
Then $W^{-1}\Lambda$ reduces to $E$, so it is the graph of a symmetric
matrix
\[
 S=\begin{pmatrix}x&y\\y&z\end{pmatrix}
 \in p\operatorname{Sym}_2(R).
\]
In this graph chart, the lower symmetric translation $n_-(C)$ sends
$S$ to $S+C$. Choose
\[
 C=\begin{pmatrix}0&-y\\-y&-z\end{pmatrix};
 \qquad S+C=S_x:=\begin{pmatrix}x&0\\0&0\end{pmatrix}.
\]
The Levi element $m(D_0)$, with $D_0=\operatorname{diag}(1,-1)$,
fixes every graph $S_x$, since
$D_0^{-t}S_xD_0^{-1}=S_x$. Thus
$n_-(C)^{-1}m(D_0)n_-(C)$ stabilizes the graph of $S$.

We must check that its conjugate by $W$ belongs to the original
Siegel parabolic. For a symmetric matrix
$C=\begin{psmallmatrix}0&c\\c&d\end{psmallmatrix}$, direct
multiplication gives
\[
\begin{aligned}
 Wn_-(C)W^{-1}
 &=\begin{pmatrix}
 1&0&0&0\\-c&1&0&-d\\0&0&1&c\\0&0&0&1
 \end{pmatrix}\\
 &=m\!\begin{pmatrix}1&0\\-c&1\end{pmatrix}
   n_+\!\begin{pmatrix}0&0\\0&-d\end{pmatrix}.
\end{aligned}
\]
In particular, $p_C:=Wn_-(C)W^{-1}$ belongs to $P(R)$ and has
Levi determinant $1$. Also, direct multiplication gives
$Wm(D_0)W^{-1}=m(D_0)=:p_0$. Therefore
$p_C^{-1}p_0p_C$ belongs to $P(R)$, stabilizes the original graph
$W\Lambda_S$, and has Levi determinant $-1$. Finally, conjugating
back by the parabolic element used to put $\bar\Lambda$ in standard
position preserves the Levi-determinant character. This proves the
lemma in all three cases.
\end{proof}

\begin{lemma}[The integral parabolic image]
\label{lem:integral-parabolic-image}
Let $N=\prod_{i=1}^m p_i^{a_i}$, put $R_N=\mathbb Z/N\mathbb Z$ and
$R_i=\mathbb Z/p_i^{a_i}\mathbb Z$, and let
$P_N^{\mathrm{int}}$ be the reduction of the integral Siegel parabolic.
Set $D=\operatorname{diag}(-1,1)$. Then
\[
 P_N^{\mathrm{int}}
 =U(R_N)\rtimes
   \bigl(\mathrm{SL}_2(R_N)\cdot\{I,D\}\bigr),
\]
where $U(R_N)$ is the symmetric unipotent subgroup. Under the Chinese
remainder isomorphism this becomes
\[
 P_N^{\mathrm{int}}
 \cong\left(\prod_{i=1}^m P^1(R_i)\right)
       \rtimes\langle\varepsilon\rangle,
\]
where $\varepsilon$ is the simultaneous determinant-$-1$ element in
all local factors. Its component is the identity when $-1=1$ in the
corresponding residue ring.
\end{lemma}

\begin{proof}
The integral symmetric unipotent subgroup reduces onto $U(R_N)$.
The integral Levi subgroup is $\mathrm{GL}_2(\mathbb Z)$, whose
reduction has determinant $1$ or $-1$. The reduction map
$\mathrm{SL}_2(\mathbb Z)\to\mathrm{SL}_2(R_N)$ is surjective, since
$\mathrm{SL}_2(R_N)$ is generated by elementary matrices and these
lift to integral elementary matrices. Every determinant-$-1$ class
is obtained from a determinant-one class by multiplication by $D$.
This proves the first description. The Chinese remainder theorem
identifies the symmetric unipotent subgroup and the determinant-one
Levi subgroup with the products of their local counterparts. The
remaining determinant sign is common to all factors, giving the second
description.
\end{proof}

\begin{theorem}[Multiplicativity at every level]
\label{thm:all-level-multiplicativity}
For every $N\ge2$ with prime-power factorization
$N=\prod_{i=1}^m p_i^{a_i}$,
\[
 \displaystyle
 C_0(N)=\prod_{i=1}^m C_0(p_i^{a_i}).
\]
With the empty-product convention, the same formula holds for $N=1$.
\end{theorem}

\begin{proof}
By the finite-quotient description in Section~\ref{sec:finite-quotient},
$C_0(N)$ is the number of $P_N^{\mathrm{int}}$-orbits on
$\mathcal L(R_N)$. The Chinese remainder theorem identifies
$\mathcal L(R_N)$ with $\prod_i\mathcal L(R_i)$, and
Lemma~\ref{lem:integral-parabolic-image} identifies the acting group
with
$\bigl(\prod_iP^1(R_i)\bigr)\rtimes\langle\varepsilon\rangle$.

We first show that the action of $\varepsilon$ does not enlarge the
orbits of $\prod_iP^1(R_i)$. Fix a tuple $(\Lambda_i)_i$. For each
$i$, apply the local component $\varepsilon_i$ to obtain
$\varepsilon_i\Lambda_i$. By Lemma~\ref{lem:reflection-stabilizer},
there is an element $s_i$ in the stabilizer of $\varepsilon_i\Lambda_i$
whose Levi determinant is $-1$. Hence $s_i\varepsilon_i$ has
Levi determinant $1$ and
$(s_i\varepsilon_i)\Lambda_i=\varepsilon_i\Lambda_i$.
Thus the action of $\varepsilon$ on the tuple is already realized by
an element of $\prod_iP^1(R_i)$. The global orbits are therefore
exactly the orbits of this product group, and their number is the
product of its local orbit counts.

For each $i$, the local groups $P^1(R_i)$ and $P^{\pm}(R_i)$ have
the same orbit sets. Indeed, if $g\in P^{\pm}(R_i)$ has Levi
determinant $-1$, choose, by Lemma~\ref{lem:reflection-stabilizer},
a determinant-$-1$ element $s$ stabilizing $g\Lambda$.
Then $sg\in P^1(R_i)$ and $(sg)\Lambda=g\Lambda$. Thus every
$P^{\pm}(R_i)$-orbit is already a $P^1(R_i)$-orbit. The local
$P^{\pm}(R_i)$-orbit counts are precisely $C_0(p_i^{a_i})$ by the
finite-quotient description. Multiplying these local counts proves
the theorem.
\end{proof}

For odd primes, the local factor $c_p(a)$ is given by
\eqref{eq:intro-odd-local}. At $p=2$, the local factor $c_2(n)$ is
given by Theorem~\ref{thm:full-dyadic-count}. We obtain the following formula, valid for every positive integer $N$.

\begin{corollary}[Zero-dimensional cusp count at every level]
\label{cor:all-level-c0}
For every $N\ge1$,
\[
 \displaystyle
 C_0(N)=c_2(v_2(N))
 \prod_{\substack{p^a\parallel N\\p\text{ odd}}}c_p(a).
\]
Here $c_2(0)=1$, and the empty product is $1$. For example,
$72=2^3\cdot3^2$ gives
$C_0(72)=c_2(3)c_3(2)=12\cdot9=108$.
\end{corollary}

The formula given in \Cref{cor:all-level-c0} completes the count of zero-dimensional
boundary strata. In the next section we use this count in the
boundary-value description of the Eisenstein quotient; the
one-dimensional cusp contributions 
are already valid for every level.
\section{The Eisenstein quotient and its vector-space decomposition}
\label{sec:eisenstein-quotient}

\paragraph{Boundary normalization and cusp values.}
Let $B_N$ denote the boundary of the Satake compactification of the
Siegel modular variety attached to $\Gamma_0^{(2)}(N)$. Let
$B_N^{(1)}$ be the union, inside $B_N$, of the closures of its
one-dimensional boundary strata. For each
$\mathfrak c\in\mathcal C_1(N)$, let $X(\Gamma_{\mathfrak c})$ be the
compactified modular curve that normalizes the corresponding closure.
The normalization map is
\[
 \nu:\coprod_{\mathfrak c\in\mathcal C_1(N)}
 X(\Gamma_{\mathfrak c})\longrightarrow B_N^{(1)}\subset B_N.
\]
Every zero-dimensional boundary stratum
$\mathfrak z\in\mathcal C_0(N)$ has a nonempty finite preimage under
$\nu$; these preimages are the branches of the boundary over
$\mathfrak z$. There may be one branch or several. In particular, the
zero-dimensional cusp set is not restricted to intersections of distinct
boundary components: a cusp with only one branch still contributes one
boundary-value coordinate; the level-one boundary is the basic example.

Write $M_k(B_N)$ for the space of compatible boundary modular forms of
weight $k$. Concretely, an element is represented by a tuple of elliptic
modular forms on the normalized boundary curves, with values agreeing
in the identified one-dimensional weight fibers at all preimages lying
over the same $\mathfrak z$. Evaluation at every zero-dimensional
stratum records this common value. Its kernel consists of tuples
vanishing at every cusp of every normalized curve, hence of elliptic
cusp forms on those curves.

For even $k\ge6$, Satake's result
identifies the quotient by cusp forms with the space of such compatible
boundary forms; this is the form of the boundary theorem used in
\cite[Theorem~3.5 and Section~4]{Shukla2018}.
Satake's global surjectivity theorem
\cite[Theorem~1]{Satake1958Global} applies in genus two for
even $k>4$, hence for every even $k\ge6$. It identifies the
quotient by cusp forms with the space of such compatible boundary
forms. This boundary formulation also underlies
\cite[Section~4 and the proof of Theorem~3.5]{Shukla2018}.
Thus there is an isomorphism
\[
\mathscr E_k(N)\simeq M_k(B_N).
\]
Evaluation at the zero-dimensional strata gives a linear map
\[
\mathrm{ev}:M_k(B_N)\longrightarrow
\mathbb C^{\mathcal C_0(N)},
\]
after fixing representatives and trivializations of the weight line at
each cusp. Its kernel consists of tuples whose restriction to every
normalized boundary curve vanishes at all its cusps. Therefore
\[
\ker(\mathrm{ev})\simeq
\bigoplus_{\mathfrak c\in\mathcal C_1(N)}S_k(\Gamma_{\mathfrak c}).
\]
The point-value map is surjective for even $k>4$: as observed in the
proof of \cite[Theorem~3.5]{Shukla2018}, one may choose Siegel--Eisenstein
series whose boundary constant terms isolate the individual
zero-dimensional cusps. This is a statement about the cusp-value
coordinates; it does not mean that the resulting boundary section
vanishes identically on every open boundary curve incident to that cusp.
We obtain the following result.

\begin{theorem}[Eisenstein quotient and vector-space decomposition]
\label{thm:eisenstein-quotient}
Let $N\ge1$ and let $k\ge6$ be even. There is a short exact sequence
\[
0\longrightarrow
\bigoplus_{\mathfrak c\in\mathcal C_1(N)}S_k(\Gamma_{\mathfrak c})
\longrightarrow \mathscr E_k(N)
\overset{\mathrm{ev}}{\longrightarrow}
\mathbb C^{\mathcal C_0(N)}\longrightarrow0.
\]
It splits as a sequence of complex vector spaces after choosing
Siegel--Eisenstein series with independent zero-dimensional cusp values.
The Klingen--Eisenstein lifts of
\cite[Corollary~3.4]{Shukla2018} provide the lifts of the kernel
summands. Therefore
\[
\displaystyle
\mathscr E_k(N)\simeq
\mathbb C^{\mathcal C_0(N)}\oplus
\bigoplus_{\mathfrak c\in\mathcal C_1(N)}S_k(\Gamma_{\mathfrak c})
\]
as a complex vector space. In particular,
\[
\displaystyle
\dim M_k(\Gamma_0^{(2)}(N))-
\dim S_k(\Gamma_0^{(2)}(N))
=C_0(N)+\sum_{\mathfrak c\in\mathcal C_1(N)}
\dim S_k(\Gamma_{\mathfrak c}).
\]
No canonical or Hecke-stable splitting is asserted.
\end{theorem}

\begin{proof}
Let
\[
\Phi:
M_k(\Gamma_0^{(2)}(N))
\longrightarrow M_k(B_N)
\]
be the boundary restriction map. By Satake's boundary
surjectivity theorem, valid in genus two for even
$k>4$, this map is surjective and its kernel is
$S_k(\Gamma_0^{(2)}(N))$. Therefore, it induces
an isomorphism
$\mathscr E_k(N)\simeq M_k(B_N)$.

We work with the description of $M_k(B_N)$ in terms
of the normalized boundary curves
$X(\Gamma_{\mathfrak c})$, for
$\mathfrak c\in\mathcal C_1(N)$.
Under this description, evaluation at the
zero-dimensional strata defines a linear map
\[
\operatorname{ev}:
M_k(B_N)\longrightarrow
\mathbb C^{\mathcal C_0(N)},
\]
where the weight fibers have been trivialized.
An element of $\ker(\operatorname{ev})$ restricts
to a modular form vanishing at every cusp of every
normalized boundary curve. Hence its restriction
to each $X(\Gamma_{\mathfrak c})$ is an elliptic
cusp form.

Conversely, a collection
\[
(f_{\mathfrak c})_{\mathfrak c\in\mathcal C_1(N)}
\in
\bigoplus_{\mathfrak c\in\mathcal C_1(N)}
S_k(\Gamma_{\mathfrak c})
\]
vanishes at every cusp of every normalized boundary
curve. Therefore the values on all branches over
each zero-dimensional stratum agree, and the
collection defines a compatible boundary form
with zero evaluation.

This argument applies equally to strata with
a single branch and to strata with several branches.
We obtain
\[
\ker(\operatorname{ev})
\simeq
\bigoplus_{\mathfrak c\in\mathcal C_1(N)}
S_k(\Gamma_{\mathfrak c}).
\]

Next, surjectivity of $\operatorname{ev}$ follows
from the Siegel--Eisenstein series described in the
proof of \cite[Theorem~3.5]{Shukla2018}. For every
zero-dimensional cusp $\mathfrak z$, one can choose
a Siegel--Eisenstein series $F_{\mathfrak z}$ whose
zero-dimensional cusp-value vector is the coordinate
vector associated with $\mathfrak z$, after
normalization. Thus the evaluation vectors form
a basis of $\mathbb C^{\mathcal C_0(N)}$.

It remains to describe the kernel summands inside
the Eisenstein quotient. By
\cite[Corollary~3.4 and its proof]{Shukla2018},
for every one-dimensional cusp $\mathfrak c$ and
every $f\in S_k(\Gamma_{\mathfrak c})$, there is a
Klingen--Eisenstein lift $E_{\mathfrak c}(f)$ whose
boundary restriction is $f$ on the chosen component
and zero on every inequivalent one-dimensional
component.
Since $f$ is cuspidal, it vanishes at every cusp
of its boundary curve. Consequently,
$E_{\mathfrak c}(f)$ has zero value at every
zero-dimensional boundary stratum and hence
belongs to the kernel of evaluation.
The Klingen--Eisenstein lifts therefore realize
the direct summands of $\ker(\operatorname{ev})$
inside $\mathscr E_k(N)$.

Finally, choosing the Siegel--Eisenstein series
$F_{\mathfrak z}$ gives a linear right inverse to
$\operatorname{ev}$. Thus the short exact sequence
splits as a sequence of complex vector spaces.
We obtain
\[
\mathscr E_k(N)\simeq
\mathbb C^{\mathcal C_0(N)}
\oplus
\bigoplus_{\mathfrak c\in\mathcal C_1(N)}
S_k(\Gamma_{\mathfrak c}).
\]
Taking dimensions gives the asserted identity.
\end{proof}
The decomposition separates two genuinely different parts. The
zero-dimensional cusp count gives the dimension of the Siegel--Eisenstein
complement, while the Klingen term is determined by the previously known
one-dimensional cusp classification. Fix a vector-space splitting in
Theorem~\ref{thm:eisenstein-quotient}, and denote the image of its section
by $\mathscr E_k^{\mathrm{Sieg}}(N)$. This notation refers to the chosen
complement, not to a canonical subspace. In particular,
\[
\dim \mathscr E_k^{\mathrm{Sieg}}(N)=C_0(N),
\]
where the Siegel complement depends on a choice of splitting and is not
being asserted to be a Hecke eigenspace decomposition.

\subsection{The explicit one-dimensional cusp indexing}
\label{subsec:one-dimensional-cusps}

We recall the explicit indexing of the one-dimensional cusps
from \cite[Corollary~3.3]{Shukla2018}. We use the isomorphism
\(\jmath\) introduced in \cite[Section~2]{Shukla2018}, which
interchanges the first two rows and the first two columns and
identifies the symplectic realization used there with the
standard realization used in this paper. In particular,
\(\jmath(\Gamma_0(N))=\Gamma_0^{(2)}(N)\).

Write
\[
N=\prod_{i=1}^{m}p_i^{n_i},
\]
where the \(p_i\) are distinct primes. Put
\[
M_\gamma=\gcd\left(\gamma,\frac{N}{\gamma}\right),
\qquad
L_{\gamma,\delta}
=\gcd\left(\frac{\delta^2}{\gamma},
                 \frac{N}{\gamma}\right).
\]
Following \cite[Corollary~3.3]{Shukla2018}, a complete
and minimal system of representatives for the double cosets
\[
Q(\mathbb Q)\backslash
\operatorname{GSp}_4(\mathbb Q)/\Gamma_0(N)
\]
is given by two families. The first consists of
\[
g_1(\gamma,x)=
\begin{pmatrix}
1&0&0&0\\
0&1&0&0\\
0&0&1&0\\
\gamma x&0&0&1
\end{pmatrix},
\qquad
1\leq\gamma\leq N,\quad \gamma\mid N,
\]
and the second consists of
\[
g_3(\gamma,\delta,y)=
\begin{pmatrix}
1&0&0&0\\
0&1&0&0\\
\delta&0&1&0\\
\gamma y&\delta&0&1
\end{pmatrix},
\]
where
\[
1<\delta<\gamma\leq N,\qquad
\gamma\mid N,\qquad
\delta\mid N,\qquad
\delta\mid\gamma,\qquad
\gamma\mid\delta^2.
\]

The parameters \(x\) and \(y\) are chosen as follows.
For a positive divisor \(d\mid N\), put
\[
P_d(N)=
\prod_{\substack{1\leq i\leq m\\p_i\nmid d}}
p_i^{n_i}.
\]
For fixed \(\gamma\) and \(\delta\), define the
parameter sets
\[
X_\gamma=
\begin{cases}
\{1\},&M_\gamma=1,\\[1mm]
\left\{
M_\gamma+\zeta P_{M_\gamma}(N):
\zeta\in(\mathbb Z/M_\gamma\mathbb Z)^\times
\right\},&M_\gamma>1,
\end{cases}
\]
and
\[
Y_{\gamma,\delta}=
\begin{cases}
\{1\},&L_{\gamma,\delta}=1,\\[1mm]
\left\{
L_{\gamma,\delta}+\theta P_{L_{\gamma,\delta}}(N):
\theta\in(\mathbb Z/L_{\gamma,\delta}\mathbb Z)^\times
\right\},&L_{\gamma,\delta}>1.
\end{cases}
\]
We take \(x\in X_\gamma\) and
\(y\in Y_{\gamma,\delta}\). Thus, when a modulus is
\(1\), the corresponding auxiliary unit-parameter set is
empty, as in \cite[Corollary~3.3]{Shukla2018}, and the
distinguished base choice is \(x=1\) or \(y=1\),
respectively. In all cases the chosen integer representatives
are coprime to \(N\). The parameter multiplicities are
therefore
\[
|X_\gamma|=\varphi(M_\gamma),
\qquad
|Y_{\gamma,\delta}|=\varphi(L_{\gamma,\delta}),
\]
where \(\varphi(1)=1\).

As noted in \cite{Shukla2018}, the one-dimensional cusps
are represented by the inverses of the matrices in
Corollary~3.3. Hence, in the symplectic realization used
here, the corresponding cusp representatives are
\[
\jmath\bigl(g_1(\gamma,x)^{-1}\bigr)
\qquad\text{and}\qquad
\jmath\bigl(g_3(\gamma,\delta,y)^{-1}\bigr).
\]

We recall the associated elliptic groups, following
\cite[Section~2]{Shukla2018}. In the symplectic realization
used there, for
\[
q=
\begin{pmatrix}
 *&*&*&*\\
 0&a&b&*\\
 0&c&d&*\\
 0&0&0&*
\end{pmatrix}\in Q(\mathbb Q),
\]
the projection
\(\omega_1:Q(\mathbb Q)\longrightarrow
\operatorname{SL}_2(\mathbb Q)\) is defined by
$\omega_1(q)=
\begin{pmatrix}
a&b\\c&d
\end{pmatrix}$.
For \(g\in\operatorname{GSp}_4(\mathbb Q)\), put
\[
\Gamma_g:=
\omega_1\left(
g^{-1}\Gamma_0(N)g\cap Q(\mathbb Q)
\right).
\]
We use the corresponding notation
\(\Gamma_{\jmath(g)}\) for the elliptic group attached to
the cusp represented by \(\jmath(g)\), as in
\cite[Corollary~3.4]{Shukla2018}.

We write
$\Gamma_0^{\mathrm{ell}}(N)
=
\left\{
\begin{pmatrix}a&b\\c&d\end{pmatrix}
\in \mathrm{SL}_2(\mathbb Z):
c\equiv 0\pmod N
\right\}$
for the elliptic Hecke congruence subgroup of level $N$.
This is the subgroup denoted by $\Gamma_0^2(N)$
in \cite{Shukla2018}. As in
\cite[Section~5]{Shukla2018}, the elliptic groups attached
to the two families of one-dimensional cusps satisfy
\[
\Gamma_{\jmath(g_1(\gamma,x)^{-1})}
=\Gamma_0^{\mathrm{ell}}(N),
\qquad
\Gamma_{\jmath(g_3(\gamma,\delta,y)^{-1})}
\subseteq\Gamma_0^{\mathrm{ell}}(\delta).
\]

Combining the two families of one-dimensional cusps with
the zero-dimensional contribution, we obtain, for even
\(k\geq6\),
\begin{align*}
&\dim M_k(\Gamma_0^{(2)}(N))
-\dim S_k(\Gamma_0^{(2)}(N))\\
={}&C_0(N)
+\left(
\sum_{\gamma\mid N}
\varphi\left(\gcd\left(\gamma,\frac{N}{\gamma}\right)\right)
\right)
\dim S_k(\Gamma_0^{\mathrm{ell}}(N))\\
&\quad+
\sum_{\substack{1<\delta<\gamma,\ \gamma\mid N\\
                 \delta\mid\gamma,\ \gamma\mid\delta^2}}
\ \sum'\dim S_k(\Gamma_{\jmath(h)}).
\end{align*}
For each fixed \(\gamma\) and \(\delta\), the primed
summation runs through all one-dimensional cusps
\(\jmath(h)\) of the form
$\jmath(h)=
\jmath\bigl(g_3(\gamma,\delta,y)^{-1}\bigr)$,
with $y\in Y_{\gamma,\delta}$.

This is the codimension formula of
\cite[Theorem~3.5]{Shukla2018}, with the zero-dimensional
cusp count \(C_0(N)\) now determined for every positive
integer \(N\). Only the zero-dimensional term is new; the
one-dimensional cusp indexing and the
Klingen--Eisenstein construction are retained from
\cite{Shukla2018}.

\section{Conclusion}
\label{sec:conclusion}

We have determined the number of zero-dimensional cusps of
$\Gamma_0^{(2)}(N)$ for every positive integer $N$. The main
step is an explicit orbit--stabilizer analysis at levels
$N=2^n$, which yields a closed formula for the previously
missing local factor at the prime $2$. Combining this with
the known odd-prime factors and the multiplicativity result
gives an explicit product formula for the zero-dimensional
cusp count at arbitrary levels.

We have also applied this count to the Eisenstein quotient
of scalar-valued Siegel modular forms. Together with the
known one-dimensional cusp indexing and the
Klingen--Eisenstein lifting construction, the result extends
the codimension formula of \cite{Shukla2018} to every
positive integer level. More precisely, for every even
weight $k\ge6$, the Eisenstein quotient fits into the
short exact sequence of
Theorem~\ref{thm:eisenstein-quotient}, which splits
noncanonically as a sequence of complex vector spaces.
The resulting decomposition separates the contribution
of the zero-dimensional cusps from the elliptic cusp-form
spaces attached to the one-dimensional boundary components.

\section*{Declaration on the Use of Generative AI}

Generative AI tools were used to assist with language editing, improving the clarity and presentation of the manuscript, and drafting and refining selected portions of its text. They were also used in the development of Python code for computational verification of selected mathematical results and in the development of Lean code supporting the formalization of selected mathematical statements and proofs. The author carefully reviewed and verified all AI-assisted material and takes full responsibility for the mathematical correctness, accuracy, and integrity of the manuscript and its contents.

%
%

\end{document}